\documentclass{amsart}
\usepackage{array}
\newcolumntype{P}[1]{>{\raggedright\let\newline\\\arraybackslash\hspace{0pt}}m{#1}}
\usepackage{graphicx,verbatim, amsmath, amssymb, amsthm, amsfonts, epsfig, amsxtra,ifthen,mathtools,
caption,enumitem,hhline,bbm,capt-of,longtable}	
\usepackage{refcount}

\newtheorem{proposition}{Proposition}[subsection]
\newtheorem{theorem}[proposition]{Theorem}
\newtheorem{corollary}[proposition]{Corollary}
\newtheorem{lemma}[proposition]{Lemma}

\theoremstyle{definition}

\theoremstyle{remark}
\newtheorem{remark}[proposition]{Remark}

\numberwithin{equation}{section}

\usepackage[bookmarks=true, bookmarksopen=false,%
    colorlinks=true,%
    linkcolor=darkblue,%
    citecolor=darkblue,%
    filecolor=darkblue,%
    menucolor=darkblue,%
    linktoc=all,%
    urlcolor=darkblue
]{hyperref}

\usepackage{xcolor}
\definecolor{darkblue}{cmyk}{1,0.3,0,0.1}  

\usepackage{color}

\newcommand{\margincolor}{red}      
\definecolor{darkgreen}{rgb}{0,0.7,0}

\newcounter{margincounter}
\newcommand{\marginnum}{
\ifnum\value{margincounter}<10
\textcolor{\margincolor}{\begin{picture}(0,0)\put(2.2,2.4){\circle{9}}\end{picture}\footnotesize\arabic{margincounter}}
\else\ifnum\value{margincounter}<100
\textcolor{\margincolor}{\begin{picture}(0,0)\put(4.256,2.5){\circle{11}}\end{picture}\footnotesize\arabic{margincounter}}
\else
\textcolor{\margincolor}{\begin{picture}(0,0)\put(6.8,2.5){\circle{14}}\end{picture}\footnotesize\arabic{margincounter}}
\fi\fi
}

\makeatletter
\newcommand{\switchmargin}{
\if@reversemargin
\normalmarginpar
\else
\reversemarginpar
\fi
}
\makeatother

\newcommand{\newword}[1]{\textbf{\emph{#1}}}

\newcommand{\Con}{\mathsf{Con}}
\newcommand{\meetCon}{\mathsf{Con}_\meet}
\newcommand{\joinCon}{\mathsf{Con}_\join}

\newcommand{\abmeetCon}{\mathsf{Con}^{\mathsf{ab}}_\meet}
\newcommand{\JIconm}[2]{\mathsf{JIcon}_\meet(#1\covered#2)}
\newcommand{\JIconj}[2]{\mathsf{JIcon}_\join(#1\covered#2)}
\newcommand{\abJIconm}{\mathsf{JIcon}^\mathsf{ab}_\meet}
\newcommand{\MIconm}{\mathsf{MIcon}_\meet}
\newcommand{\MIconj}{\mathsf{MIcon}_\join}

\newcommand{\JIrr}{\mathsf{JIrr}}
\newcommand{\MIrr}{\mathsf{MIrr}}
\newcommand{\edges}{\mathsf{edges}}
\newcommand{\nonedges}{\mathsf{nonedges}}
\newcommand{\covers}{\gtrdot}
\newcommand{\covered}{\lessdot}
\newcommand{\set}[1]{{\lbrace #1 \rbrace}}
\newcommand{\sett}[1]{{\bigl\lbrace #1 \bigr\rbrace}}

\newcommand{\pidown}{\pi_\downarrow}

\newcommand{\pdt}{\pidown^\Theta}
\newcommand{\piup}{\pi^\uparrow}
\newcommand{\pupt}{\piup_\Theta}

\newcommand{\E}{{\mathcal E}}

\newcommand{\join}{\vee}
\newcommand{\meet}{\wedge}
\renewcommand{\Join}{\bigvee}
\newcommand{\Meet}{\bigwedge}

\newcommand{\0}{{\hat{0}}}
\newcommand{\1}{{\hat{1}}}

\newcommand{\e}{\boldsymbol{e}}

\newcommand{\des}{\mathrm{des}}

\newcommand{\desedge}[3]{(#1,{}^#2{\!}_#3)}
\newcommand{\ascedge}[3]{(#1,{}_#2{\!}^#3)}

\allowdisplaybreaks

\newcommand{\labelplus}[1]
{
\label{#1}
\newcounter{#1}
\setcounter{#1}{\value{proposition}}
}
\newcommand{\setpropnumber}[1]
{
\setcounter{proposition}{\value{#1}}
\addtocounter{proposition}{-1}
}

\title[Meet-congruences for combinatorialists]{Meet the congruences: \\ Meet-congruences for combinatorialists}
\author{Nathan Reading}
\author{Tanvi Thummar}
\thanks{Partially supported by the National Science Foundation under award number DMS-2054489 and by the Simons Foundation under award number 581608.}

\begin{document}

\begin{abstract}
In this paper, we develop the theory of meet-congruences on finitary meet-semilattices from a combinatorial perspective.
We characterize the lattice of all meet-congruences on a finitary meet-semilattice and give simple descriptions of its completely join-irreducible and completely meet-irreducible elements.
We give a simple description of meet-forcing on finitary join-semidistributive meet-semilattices in terms of canonical join representations.  
We define meet-forcing in polygons and meet-contraforcing in polygons to characterize meet-congruences of finitary lower-polygonal meet-semilattices.
We consider some examples of meet-congruences including $c$\nobreakdash-Cambrian meet-congruences for all Coxeter groups and meet-congruences on the weak order on permutations, where meet-forcing involves a certain ``oriented'' subarc relation.
\end{abstract}

\maketitle


\setcounter{tocdepth}{2}
\tableofcontents


\section{Introduction}\label{intro sec}

A lattice congruence is an equivalence relation on the elements of a lattice which respects the meet and join operations. 
The interplay between universal-algebraic and order-theoretic approaches to lattice congruences leads to effective tools that have been applied in combinatorial contexts.
For instance, lattice congruences reveal interesting combinatorics related to the weak order on a finite Coxeter group and the associated quotients \cite{congruence, regions9, regions10}. 
A rich example is the family of Cambrian lattices, which are obtained as lattice quotients of the weak order modulo the Cambrian lattice congruences \cite{cambrian, sort_camb}.

A \textit{meet-congruence} is an equivalence relation on the elements of a meet-semilattice that respects the meet operation.
A \textit{meet-quotient} is the natural meet-semilattice structure on the classes of a meet-congruence.
\textit{Join-congruences} and \textit{join-quotients} are the dual notions.
In this paper, we study meet-congruences from a combinatorial perspective, motivated by the appearance of meet-quotients and join-quotients in nature. 
For instance, the one-skeleton posets of Bruhat interval polytopes are join-quotients of the weak order (\cite[Theorem~4.3]{Gaetz}).
Some interval hypergraphic posets are meet-quotients or join-quotients of the weak order on permutations \mbox{\cite[Theorem~D]{HypergraphicLattices}}.
In the sequel to this paper, we show that the $m$-Cambrian lattices are the meet-quotients of the $m$-weak order \mbox{(\cite[Theorem~8.5]{mformeet})}.

We now briefly summarize the results of this paper by first drawing a parallel to the theory of lattice congruences.
See \cite[Section 9-5]{regions9} for details.

The congruence classes of a lattice congruence on a finite lattice are intervals, and the corresponding quotient is isomorphic to the subposet consisting of the elements that are bottom elements of congruence classes, and also isomorphic to the subposet consisting of top elements.
The set of all lattice congruences on any lattice $L$, called the congruence lattice and denoted by $\Con(L)$, forms a distributive lattice under the refinement.
For that reason, it is essential to understand the join of join-irreducible lattice congruences.
(Also for that reason, understanding the meet-irreducible lattice congruences is essentially equivalent to understanding the join-irreducible lattice congruences.)
Join-irreducible lattice congruence can be described in terms of (and in nice cases are in bijection with) join-irreducible elements.

The most basic facts about meet-congruences are similar to the most basic facts about lattice congruences.
Most importantly, given a meet-congruence $\Theta$ on a finitary meet-semilattice $L$, the classes of $\Theta$ are order-convex and each has a unique minimal element (Proposition~\ref{meet cong order}.)
Let $\pdt$ be the map that sends each element to the bottom element of its $\Theta$-class.
The quotient $L/\Theta$ is isomorphic to the subset $\pdt L$ consisting of elements that are bottom elements of $\Theta$-classes (Proposition~\ref{quot pidown}).

However, much of the combinatorics of meet-congruences is very different from the combinatorics of lattice congruences.
Most importantly, the lattice of meet-congruences on a finitary meet-semilattice is not a distributive lattice.
Instead, it is a meet-distributive (Remark~\ref{Knauer}), and therefore join-semidistributive, and coatomic lattice. 

Let $L$ be a finitary meet-semilattice and let $\meetCon(L)$ denote its lattice of meet-congruences ordered by refinement. 
In contrast to the situation for lattice congruences, completely join-irreducible meet-congruences in $\meetCon(L)$ are bijection with the edges of~$L$ (Theorem~\ref{ji mc thm}.\ref{con bij}).
We say a meet-congruence $\Theta$ contracts an edge $x\covered y$ if $x\equiv_\Theta y$.
Then $\Theta$ is the join of the completely join-irreducible meet-congruences corresponding to the edges contracted by~$\Theta$ (Theorem~\ref{ji mc thm}.\ref{join_smallest_meet_cong}).
The edges below join-irreducible elements of~$L$ correspond to atoms of $\meetCon(L)$ (Corollary~\ref{meetCon atoms}).
We say that an edge $x\covered y$ meet-forces an edge $a\covered b$ if every meet-congruence that contracts $x\covered y$ also contracts $a\covered b$.

On the other hand, completely meet-irreducible meet-congruences are in bijection with elements in $L$, excluding the minimal element (Theorem~\ref{mi mc thm}.\ref{mi mc bij}).
Each completely meet-irreducible meet-congruence has exactly two equivalence classes (Theorem~\ref{mi mc thm}.\ref{2 classes}) and is a coatom of $\meetCon(L)$ (Theorem~\ref{mi mc thm}.\ref{mi coatom}).
In particular, $\meetCon(L)$ is coatomic.
There is also a unique most-efficient expression for $\Theta$ as a meet of meet-irreducible meet-congruences:
It is the meet of the meet-irreducible meet-congruences corresponding to the join-irreducible elements of $\pdt L$ (Theorem~\ref{mi mc thm}.\ref{minimal meet of mi}).

We prove some additional results on meet-congruences when $L$ has special properties.
When $L$ is meet-semidistributive, the meet-congruence classes of a completely join-irreducible meet-conguence are intervals. (Proposition~\ref{m-sd JIcon}).
Still assuming meet-semidistributivity, we give an explicit description of the meet-forcing among edges using canonical join-representations (Theorem~\ref{semi forcing}).
We also establish local descriptions of meet-congruences in meet-semilattices that have a lot of polygons, analogous to known results about lattice congruences of polygonal lattices \cite[Section~9-6]{regions9}.
In particular, we characterize the set of edges contracted by a meet-congruence of a finitary lower-polygonal meet-semilattice through meet-forcing in polygons (Theorem~\ref{mc and lp forcing}).
We also use meet-contraforcing in polygons to describe the set of edges that remain uncontracted by a meet-congruence of a finitary lower-polygonal meet-semilattice in terms of the join-irreducible elements in the associated meet-quotient (Theorem~\ref{contra}).

The theory we develop focuses on meet-congruences (Section~\ref{meetcomb sec}).
However, all our results can be translated to statements about join-congruences, and we give these translations in Section~\ref{joincomb sec}.

We now outline a few examples of meet-congruences on the weak on a Coxeter group that are treated in Section~\ref{weak sec} or in other papers. 
We characterize the $c$\nobreakdash-Cambrian meet-congruences on a Coxeter group, which coincide with the $c$-Cambrian lattice congruences when the Coxeter group is finite (Theorem~\ref{camb meet gen}).
Similarly, we extend the $c$-biCambrian lattice congruences on finite Coxeter groups to $c$-biCambrian meet-congruences for all Coxeter groups (Theorem~\ref{bicamb meet gen}).
We also characterize the join of two opposite $c$-Cambrian meet-congruences, which is the meet-congruence associated to the map that sends any element of the Coxeter group to its left descent set (Theorem~\ref{des m=1}).

Particularly for the weak order on $S_n$, we characterize (Theorem~\ref{perm forcing}) meet-forcing among edges using a variation of the subarc relation that characterizes lattice-forcing among edges \cite[Theorem~4.4]{arcs}. 
We also study a family of meet-congruences on $S_n$ called the arc-based meet-congruences (Section~\ref{ab mc sec}).
Every edge in the weak order on $S_n$ specifies an arc, and a meet-congruence is arc-based if any two edges specifying the same arc are either both contracted or neither contracted.
The lattice of all arc-based meet-congruences $\abmeetCon(S_n)$ is a distributive lattice and a sublattice of $\meetCon(S_n)$.
A join-irreducible arc-based meet-congruence in $\abmeetCon(S_n)$ is specified by a unique arc contracted by it (Theorem~\ref{ac mc dist}).

We close this introduction by mentioning some examples of meet-congruences in combinatorially significant lattices that we investigate in our future works \cite{mformeet} and~\cite{fanmeet}.

The $m$-weak order is a generalization of the weak order on Coxeter groups that was defined in  \cite{Cataland} to generalize the Cambrian lattices of~\cite{cambrian}.
In \cite{mformeet}, we show that meet-congruences play a role in the combinatorics of the $m$-weak order analogous to the role of lattice congruences in the combinatorics of the weak order.
We show that the \mbox{$m$-Cambrian} lattices are meet-quotients of the \mbox{$m$-weak} order modulo meet-congruences of the $m$-weak order that we call \mbox{$m$-Cambrian} meet-congruences.
Moreover, we define an $m$-version of the left descent map, motivated by the corresponding meet-congruence.

Any lattice congruence of the weak order defines a fan that coarsens the Coxeter fan, and the combinatorics of the fan is closely tied to the quotient lattice \cite{con_app}.
Only some meet-congruences define fans, and we call these fan-based meet-congruences.
We study fan-based meet-congruences in \cite{fanmeet} and establish many combinatorial results analogous to the results for lattice congruences.
Among these results, we determine homotopy types of intervals and show that the Hasse diagram of the quotient agrees, as a graph, with the $1$-skeleton of the dual sphere to the coarsened fan.
Every linear extension of such a meet-quotient is a shelling order of the coarsened fan.
We apply these results to the join-congruences associated to Bruhat interval polytopes \cite{Gaetz} to recover the result of Gaetz and Hersh \cite[Theorem~1.1]{GaetzHersh} on homotopy types of intervals and to prove new results.
We also apply these results to hypergraph polytopes and the associated posets~\cite{BBM,HypergraphicLattices} in the cases where the posets are meet- or join-quotients of the weak order.
The results on fan-based meet-congruences appear to be new in this setting.
In~\cite{fanmeet}, we also generalize a result of \cite{HypergraphicLattices} from interval hypergraphs to general hypergraphs by giving a criterion for which hypergraphs define meet-quotients and join-quotients. 

\subsubsection*{Acknowledgements}
The authors thank Christian Gaetz for proposing a systematic study of meet-congruences of the weak order during a talk at FPSAC 2023 in Davis, CA and in \cite[Section~1.2.2]{Gaetz}.

\subsubsection*{Non-AI Statement}
This paper, including research, writing, and figures, was created without the use of artificial intelligence.
 
\section{Meet-congruences for combinatorialists}\label{meetcomb sec}
In this section, we give the basic definitions and combinatorial facts surrounding congruences and quotients of semilattices.
Some facts proved here will not be surprising to people who have studied semilattice congruences, but our emphasis is on developing tools for the combinatorial study of specific semilattice congruences and quotients of specific semilattices, and as far as we are aware, this is the first systematic attempt to develop such tools.

A \newword{semilattice} is a set with an associative, commutative, idempotent binary operation.  
There is a natural partial order on a semilattice, with relations $x\le y$ if and only if the operation applied to $x$ and $y$ yields $x$.
In general, the operation applied to $x$ and $y$ is the greatest lower bound or ``meet'' of $x$ and $y$ in this partial order.
Accordingly, for most of this paper, we realize semilattices combinatorially as partially ordered sets admitting a meet operation and we use the usual symbol ``$\meet$'' for that operation.
Moving forward, we refer more specifically to meet-semilattices rather than semilattices.
Since many of our examples of meet-semilattices happen to be lattices (that is, they admit a join operation as well), we will always refer to meet-congruences, rather than congruences, and when we mention lattice congruences, we will always refer to them as lattice congruences, thus completely avoiding the ambiguity of referring to a ``congruence'' without further specificity.  

All of what we do applies equally well to join-semilattices. 
One realizes a semilattice as a join-semilattice by defining a partial order with $x\le y$ if and only if the operation applied to $x$ and $y$ yields $y$.
The operation is the least upper bound or ``join'', and we write $\join$ for the operation.
We will prove all of our general results for meet-sublattices and then give ``translations'' into the language of join-semilattices in Section~\ref{joincomb sec}.

The title of this section is deliberately similar to that of \cite[Section~9-5]{regions9}, and we will cover the material in a somewhat analogous order, with the goal of highlighting the similarities and differences between lattice congruences and meet-congruences.

\subsection{Basic facts}\label{basics sec}
We assume the most basic definitions surrounding partially ordered sets, including chains, antichains, upper bounds, and lower bounds.

A partially ordered set $L$ is \newword{finitary} if for every $x\in L$, the set $\set{z\in L:z\le x}$ is finite.
It is a \newword{meet-semilattice} if every pair of elements has a \newword{meet} (greatest lower bound).
We fix $L$ to be a finitary meet-semilattice.
Thus $L$ has a \newword{smallest element} $\0$, meaning that $\0\le x$ for all $x\in L$.
Equivalently, $\0$ is the unique minimal element of $L$.
We write $x\meet y$ for the meet of $x,y\in L$.
Since $x\meet y$ exists for all~$x$ and~$y$, also every finite, nonempty subset $S\subseteq L$ has a meet, written $\Meet S$.
The meet $\Meet\emptyset$ exists if and only if $L$ has a largest element $\1$, in which case $\Meet\emptyset=\1$.

From now on, we assume that $L$ is a finitary meet-semilattice.
If $x$ and $y$ have an upper bound $b$ in $L$, then they have a \newword{join} (least upper bound) $x\join y$ (the meet of the set of upper bounds of $x$ and $y$ that are less than or equal to $b$).
Similarly, if $S$ is a finite subset of $L$ that has an upper bound in $L$, then $S$ has a join $\Join S$.
(The fact that $\Join\emptyset$ exists is equivalent to the fact that $L$ has a smallest element~$\0$.)
We will also be interested in the special cases where $L$ is finite and/or is a \newword{lattice}, meaning that \emph{every} pair of elements has an upper bound and thus a join.
Given that $L$ is a finitary meet-semilattice, it has a~$\1$ if and only if it is a finite lattice.

\begin{figure}
\scalebox{1.00}{\includegraphics{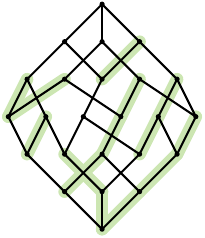}}
\quad
\scalebox{1.00}{\includegraphics{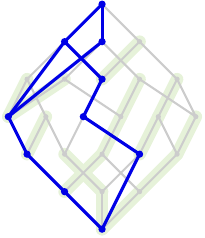}}
\quad
\scalebox{1.00}{\includegraphics{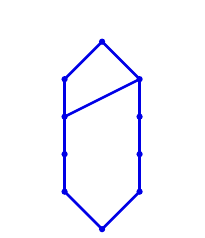}}
\caption{A meet-congruence and its quotient}
\label{meetcong ex fig}
\end{figure}

Given an equivalence relation $\Theta$ on $L$ we will write $x\equiv_\Theta y$ to mean that $x$ and $y$ are equivalent modulo $\Theta$, or, when the equivalence relation is known from context, we will simply write $x\equiv y$.
A \newword{meet-congruence} on a meet-semilattice $L$ is an equivalence relation $\Theta$ such that if $x_1\equiv_\Theta x_2$ and $y_1\equiv_\Theta y_2$, then $x_1\meet y_1\equiv_\Theta x_2\meet y_2$.
Equivalently, if $x,y,z\in L$ and $x\equiv_\Theta y$, then $x\meet z\equiv_\Theta y\meet z$.
The left picture of Figure~\ref{meetcong ex fig} shows an example of a meet-congruence on a meet-semilattice $L$.
In the picture, a pair of distinct elements is congruent if and only if one element can be reached from the other by traversing the shaded edges.
The meet-semilattice $L$ happens to also be a lattice, and happens to be the weak order on $S_4$ that appears in Section~\ref{perm sec}.
The right picture shows the quotient of $L$ modulo the meet-congruence, defined below, while the middle picture illustrates a characterization of the quotient that will appear below in Proposition~\ref{quot pidown}.

If $L$ is also a lattice, then a \newword{lattice congruence} on $L$ is a meet-congruence that also satisfies the analogous condition on joins.

A \newword{meet-sublattice} of a meet-semilattice $L$ is a subset of $L$ that is closed under the meet operation.
A \newword{meet-homomorphism} or \newword{homomorphism of meet-semilattices} is a map $\eta:L_1\to L_2$ between meet-semilattices with the property that $\eta(x\meet y)=\eta(x)\meet\eta(y)$ for all $x,y\in L_1$.
The usual isomorphism theorems say that the image of $\eta$ is a meet-sublattice of $L_2$ and that the set of nonempty fibers of $\eta$ is a meet-congruence on $L_1$.

We characterize meet-congruences order-theoretically, analogously to the characterization of lattice congruences recorded in \cite[Proposition~9-5.2]{regions9}.
The proof is essentially the same.
A subset $S\subseteq L$ is \newword{order-convex} if it has the property that if $x,z\in S$ and $x\le y\le z$ then $y\in S$.
The following fact was pointed out in \mbox{\cite[Proposition~3.3]{BarnardMcConville}} and \cite[Proposition~37]{PilaudPoliakova}.

\begin{proposition}\labelplus{meet cong order}
An equivalence relation $\Theta$ on a finitary meet-semilattice $L$ is a meet-congruence if and only if 
\begin{enumerate}[label=\rm(\roman*), ref=(\roman*)]
\item\label{meet cong order 1}
Each $\Theta$-class is order-convex in $L$ and has a unique minimal element, and 
\item\label{meet cong order 2}
The map $\pdt$ mapping each element to the minimal element of its $\Theta$-class is order-preserving.
\end{enumerate}
\end{proposition}
\begin{proof}
Suppose $\Theta$ is a meet-congruence and let $C$ be a $\Theta$-class in $L$.
Since $L$ is finitary, $C$ has a minimal element.
If $m_1$ and $m_2$ are both minimal in $C$, then $m_1\equiv m_2$, so $m_1=m_1\meet m_1\equiv m_1\meet m_2$, so minimality implies that $m_1=m_2$.
If $x$ and $z$ are in $C$ and $x\le y\le z$, then since $x\equiv z$, also $x=x\meet y\equiv z\meet y=y$, so $y$ is in $C$.
We have shown that $C$ is order-convex and has a unique minimal element.
Suppose $x\le y$.
Because $y\equiv\pdt(y)$, also $x=x\meet y\equiv x\meet\pdt(y)$.
But then $\pdt(x)=\pdt(x\meet\pdt(y))\le(x\meet\pdt(y))\le\pdt(y)$.
We have shown that $\pdt$ is order-preserving.

Conversely, suppose $\Theta$ satisfies \ref{meet cong order 1} and~\ref{meet cong order 2} and suppose $x\equiv_\Theta y$ and $z\in L$.
Then $x\ge(x\meet z)\le z$, so $\pdt(x)\ge\pdt(x\meet z)\le\pdt(z)$.
Thus $\pdt(x\meet z)\le\pdt(x)\meet\pdt(z)$.
Also, $x\ge\pdt(x)$ and $z\ge\pdt(z)$, so $x\meet z\ge\pdt(x)\meet\pdt(z)$.
Now~\ref{meet cong order 2} says that $\pdt(x\meet z)\ge\pdt(\pdt(x)\meet\pdt(z))$.
Combining, we obtain
\[\pdt(x)\meet\pdt(z)\ge\pdt(x\meet z)\ge\pdt(\pdt(x)\meet\pdt(z)).\]
The left and right terms in this inequality are in the same $\Theta$-class, so \ref{meet cong order 1} says that $\pdt(x\meet z)\equiv\pdt(x)\meet\pdt(z)$.
Similarly, $\pdt(y\meet z)\equiv\pdt(y)\meet\pdt(z)$.
But $\pdt(x)=\pdt(y)$, so $\pdt(x\meet z)\equiv\pdt(y\meet z)$, or in other words, $x\meet z\equiv_\Theta y\meet z$.  
\end{proof}

\begin{remark}\label{recog1}
Proposition~\ref{meet cong order} is a tool for recognizing meet-congruences and meet-homomorphisms and finding natural meet-semilattice structures on sets of combinatorial objects.
Suppose $\eta:L\to S$ is a surjective set map from a finitary meet-semilattice $L$ to a set $S$.
If the nonempty fibers of the map satisfy conditions~\ref{meet cong order 1} and~\ref{meet cong order 2} from Proposition~\ref{meet cong order}, then the fibers are a meet-congruence $\Theta$ on $L$.
Furthermore, the map $\eta$ induces a bijection from $L/\Theta$ to $S$ and thereby induces a meet-semilattice structure on $S$ that makes the bijection from $L/\Theta$ to $S$ into an isomorphism.
With this meet-semilattice structure on $S$, the map $\eta$ is a meet-homomorphism.
See also Remark~\ref{recog2}.
\end{remark}

Given a meet-congruence $\Theta$ of $L$, the \newword{quotient} $L/\Theta$ is the meet-semilattice whose elements are the $\Theta$-classes, with the meet of the class of $x$ and the class of~$y$ defined to be the class of $x\meet y$.
The definition of a meet-congruence is precisely the condition necessary to make the meet operation in $L/\Theta$ well defined.
It is easy to verify that the partial ordered defined on $L/\Theta$ by this meet operation is $C_1\le C_2$ if and only if there exist $x_1\in C_1$ and $x_2\in C_2$ with $x_1\le x_2$ in $L$.
(The standard, easy argument is found, for example, in the first paragraph of the proof of \cite[Proposition~9-5.4]{regions9}.)
Therefore also, by Proposition~\ref{meet cong order}, if $x_2$ is the minimal element of $C_2$, we have $C_1\le C_2$ if and only if there exist $x_1\in C_1$ with $x_1\le x_2$ in~$L$.

We say $x$ is covered by $y$, or $y$ covers $x$ and write $x\covered y$ if $x<y$ and there does not exist $z$ with $x<z<y$.
Since $L$ is finitary, we have $x\le y$ if and only if there exist elements $x=x_0\covered x_1\covered\cdots\covered x_k=y$.

\begin{proposition}\labelplus{class cov}
Suppose $L$ is a finitary meet-semilattice and $\Theta$ is a meet-con\-gru\-ence on $L$.
Suppose $\Theta$-classes $C_1$ and $C_2$ have $C_1\covered C_2$ in $L/\Theta$.
Then there exist $x_1\in C_1$ and $x_2\in C_2$ such that $x_1\covered x_2$ in $L$.
More specifically, if $x_2$ is the minimal element of $C_2$, then there exists $x_1\in C_1$ such that $x_1\covered x_2$ in $L$.
\end{proposition}
\begin{proof}
Suppose $C_1\covered C_2$.
Since $C_1\le C_2$, there exist $x_1\in C_1$ and $x_2\in C_2$ with $x_1\le x_2$.
By Proposition~\ref{meet cong order}, we can assume that $x_2$ is the minimal element of~$C_2$.
Choose elements $x_1=y_0\covered y_1\covered\cdots\covered y_k=x_2$.
Since $C_1\covered C_2$, each $y_i$ is in $C_1$ or $C_2$, but since $x_2$ is minimal in $C_2$, and since $C_1$ is order-convex, we have $y_0,\ldots,y_{k-1}\in C_1$.
\end{proof}

\begin{remark}\label{not class cov}
For lattice congruences of a finite lattice, there is a stronger statement than Proposition~\ref{class cov}, namely that the converse of Proposition~\ref{class cov} is also true \cite[Proposition~9-5.4]{regions9}.
For meet-congruences, the converse of Proposition~\ref{class cov} is not true.
For example, suppose $L$ is the meet-semilattice (in fact, lattice) with $5$ elements $\0$, $\1$, $x$, $y$, and $z$ with $\0\covered x\covered\1$ and $\0\covered y\covered z\covered\1$ and $x$ incomparable with $y$ and with $z$.
(This is the lattice that appears later in Figure~\ref{con meet pentagon}.)
The equivalence relation $\Theta$ with classes $\set{\0,x}$, $\set{y}$, and $\set{z,\1}$ is a meet-congruence and $L/\Theta$ is $\set{\0,x}\covered\set{y}\covered\set{z,\1}$.
Thus, even though $x\covered\1$, their classes $\set{\0,x}$ and $\set{z,\1}$ do not form a cover relation.
Proposition~\ref{quot covers}, below, establishes what can be said in the converse direction to Proposition~\ref{class cov}.
\end{remark}

Given a meet-congruence $\Theta$ on $L$, let $\pdt(L)$ be the image of $\pdt$, or in other words, the subset of $L$ consisting of the bottom elements of $\Theta$-classes.
We will also write $\pdt(L)$ for the subposet of $L$ induced by the set of bottom elements of $\Theta$-classes.
We use notation like $\covered_L$ and $\covered_{\pdt(L)}$ and so forth when we need to distinguish between the partial order on $L$ and the partial order on $\pdt(L)$.
Part of the following proposition appears in \cite[Proposition~3.3]{BarnardMcConville}.
An example of the proposition is found in Figure~\ref{meetcong ex fig}.

\begin{proposition}\labelplus{quot pidown}
Suppose $L$ is a finitary meet-semilattice and $\Theta$ is a meet-con\-gru\-ence on $L$.
The subposet $\pdt(L)$ is a meet-semilattice, isomorphic to the quotient $L/\Theta$.
The map $\pdt$ is a surjective meet-homomorphism from $L$ to $\pdt(L)$.
\end{proposition}

\begin{remark}\labelplus{danger}
The assertion, in Proposition~\ref{quot pidown}, that $\pdt$ is a meet-homomorphism from $L$ to $\pdt(L)$ is 
\[\pdt(x\meet_L y)=\pdt(x)\meet_{\pdt(L)}\pdt(y),\]
where subscripts distinguish the meet in $L$ from the meet in the induced subposet~$\pdt(L)$.
The less specific statement ``$\pdt(x\meet y)=\pdt(x)\meet\pdt(y)$'' invites erroneous proofs, because one wants to interpret both meet symbols as the meet in~$L$.
However,~$\pdt(L)$ is typically not a meet-sublattice of $L$, or in other words, the meet operation in~$\pdt(L)$ is typically not the same as the meet operation in~$L$.
\end{remark}

\begin{proof}[Proof of Proposition~\ref{quot pidown}]
We write $\beta$ for the map $L/\Theta\to L$ sending each $\Theta$-class to its bottom element.
It is immediate that $\beta$ is a bijection from $L/\Theta$ to~$\pdt(L)$.
If $\beta(C_1)\le\beta(C_2)$, then $C_1\le C_2$.
Conversely, if $C_1\le C_2$ in $L/\Theta$, then there exist $x_1\in~C_1$ and $x_2\in C_2$ with $x_1\le x_2$, so that $\pdt(x_1)\le\pdt(x_2)$ by Proposition~\ref{meet cong order}.
In other words, $\beta(C_1)\le\beta(C_2)$.
We have shown that $\beta$ is an isomorphism from $L/\Theta$ to the subposet $\pdt(L)$.
Furthermore, $\pdt$ is the composition $\beta\circ\nu$, where $\nu$ is the natural homomorphism from $L$ to $L/\Theta$, and therefore $\pdt$ is a meet-homomorphism.
\end{proof}

In light of Proposition~\ref{quot pidown}, we will often refer to $\pdt(L)$ as the quotient of $L$ modulo $\Theta$.
Freese and Nation~\cite{FreeseNation} characterized the subsets of $L$ that can appear as~$\pdt(L)$ for meet-congruences~$\Theta$ on a finite meet-semilattice~$L$.
Recall that if $x$ and $y$ have an upper bound in $L$, then they have a join in $L$.
A \newword{partial join-sublattice} of~$L$ is a subset $S\subseteq L$ such that if $x,y\in S$ and $x\join y$ exists in $L$, then $x\join y\in S$.
The following proposition is \cite[Lemma~1]{FreeseNation}, rephrased in the notation of this paper.

\begin{proposition}\labelplus{quot partial}
Suppose $L$ is a finitary meet-semilattice and $S\subseteq L$.
\begin{enumerate}[label=\bf\alph*., ref=\alph*]
\item \label{qp1}
The following are equivalent.
\begin{enumerate}[label=\rm(\roman*), ref=(\roman*)]
\item \label{is pdtL}
There exists a meet-congruence $\Theta$ such that $S=\pdt(L)$.
\item \label{is partial}
$S$ is a partial join-sublattice of $L$ and contains~$\0$.
\item \label{partial char}
For all $x\in L$, the set $\set{a\in S:a\le x}$ has a unique maximal element.
\end{enumerate}
\item \label{qp2}
If $\Theta$ is a meet-congruence with $S=\pdt(L)$, the map $\pdt$ sends an element $x\in L$ to the largest element of $S$ below~$x$.
\item \label{qp3}
The map $\Theta\mapsto\pdt(L)$ is an anti-isomorphism from the set $\meetCon(L)$ of meet-congruences on $L$, partially ordered by refinement, to the set of partial join-sublattices of $L$ containing~$\0$, partially ordered by inclusion.
\end{enumerate}
\end{proposition}
\begin{proof}
We first check the equivalence of \ref{is partial} and \ref{partial char} in Assertion~\ref{qp1}.
Suppose~\ref{is partial} and let $x\in L$.
Since $\set{a\in S:a\le x}$ has an upper bound~$x$, it has a join, which is therefore the unique maximal element of $\set{a\in S:a\le x}$.
(Because $\0\in S$, this is true even when $x=\0$.)
Suppose~\ref{partial char}.
The case $x=\0$ of \ref{partial char} says that $\0\in S$.
Suppose $y,z\in S$ have an upper bound in~$L$.
Then $\set{a\in S:a\le y\join z}$ has a unique maximal element~$a$.
In particular, $a\ge y$ and $a\ge z$, and therefore $y\join z=a\in S$.

Now suppose \ref{is pdtL}.
Then $\0=\pdt(\0)$, so $\0\in S$.
Let $x,y\in S$ and suppose $x\join y$ exists in~$L$.
Since ${x\le x\join y\ge y}$, we see that $x=\pdt(x)\le\pdt(x\join y)\ge\pdt(y)=y$ by Proposition~\ref{meet cong order}.  
Thus $\pdt(x\join y)\ge x\join y$ and therefore $\pdt(x\join y)=x\join y$, or in other words $x\join y\in S$.
We see that \ref{is pdtL} implies \ref{is partial}.

Now suppose \ref{is partial}.
Define $\Theta$ to be the equivalence relation with $x\equiv y$ if and only if $\set{s\in S:s\le x}=\set{s\in S:s\le y}$.
For any $x\in L$, the join $\Join\set{s\in S:s\le x}$ exists because $L$ is finitary (so that $\set{s\in S:s\le x}$ is finite) and because $x$ is an upper bound of $\set{s\in S:s\le x}$.
By the definition of join, $\Join\set{s\in S:s\le x}$ is the unique minimal element of the $\Theta$-class of $x$.
We write $\pdt(x)$ for $\Join\set{s\in S:s\le x}$.
If $x\le y$ in $L$, then $\set{s\in S:s\le x}\subseteq\set{s\in S:s\le y}$, so $\pdt(x)\le\pdt(y)$.
Finally, if $x\le z\le y$ and $x\equiv_\Theta y$, then $\pdt(x)\le\pdt(z)\le\pdt(y)=\pdt(x)$, so $\pdt(x)=\pdt(z)$, or in other words $x\equiv z$.
We have verified the two conditions of Proposition~\ref{meet cong order}, and thus $\Theta$ is a meet-congruence.
Since $S$ is a partial join-sublattice containing~$\0$, the element $\pdt(x)=\Join\set{s\in S:s\le x}$ is in $S$ for all $x\in L$.
On the other hand, if $s\in S$, then $\pdt(s)=s$.
We see that $S=\pdt(L)$, so we see that \ref{is partial} implies~\ref{is pdtL}.
We have also proved Assertion~\ref{qp2}.
Assertion~\ref{qp3} follows immediately.
\end{proof}

We mention a very simple, but very important, corollary of Proposition~\ref{quot partial}.  
\begin{corollary}\labelplus{quot is lat}
Suppose $L$ is a finitary lattice and $\Theta$ is a meet-congruence of~$L$.
Then $\pdt(L)$ is a lattice.
\end{corollary}
\begin{proof}
Proposition~\ref{quot partial} says that $\pdt(L)$ is a partial join-sublattice of $L$, but every pair of elements of $L$ has a join, so $\pdt(L)$ is a join-sublattice.
Thus in particular it is a join-semilattice, and thus a lattice by Proposition~\ref{quot pidown}.
\end{proof}

Proposition~\ref{quot partial}.\ref{qp3} is particularly striking in the case where $L$ is a lattice, and we state that case here for emphasis.

\begin{corollary}\labelplus{quot full}
If $L$ is a finitary lattice, then $\Theta\mapsto\pdt(L)$ is an anti-isomorphism from the set $\meetCon(L)$ of meet-congruences on $L$, partially ordered by refinement, to the set of join-sublattices of $L$ containing~$\0$, partially ordered by inclusion.
\end{corollary}

\begin{remark}\label{recog2}
Proposition~\ref{quot partial}.\ref{qp1} is an effective tool for recognizing when a subset~$S$ of a finitary meet-semilattice $L$ is in fact a quotient of $L$ modulo a meet-congruence.
The proposition also identifies the meet-congruence $\Theta$ explicitly by giving the map $\pdt$.
In contrast to the situation in described in Remark~\ref{recog1}, there is no need to know, in advance, a map from $L$ to $S$.  
\end{remark}

\begin{remark}
If $L$ is a finitary lattice and $\Theta$ is a lattice congruence, then Proposition~\ref{quot partial}.\ref{qp1} says that the set $\pdt(L)$ is a join-sublattice and contains~$\0$.
(Compare~\mbox{\cite[Proposition~9-5.8]{regions9}}.)
It would be interesting to give a lattice-analog of Proposition~\ref{quot partial}.\ref{qp1} by giving necessary and sufficient conditions (perhaps in the finite case) on a join-sublattice $S$ of $L$ for the existence of a lattice congruence $\Theta$ such that $S=\pdt(L)$.
\end{remark}

\begin{proposition}\labelplus{quot covers}
Suppose $L$ is a finitary meet-semilattice and $\Theta$ is a meet-con\-gru\-ence on $L$.
For each $x$ in the quotient $\pdt(L)$, the set of elements covered by~$x$ in $\pdt(L)$ is the set of maximal elements of the set $\{\pdt(a):a\covered_L x\}$.
\end{proposition}

\begin{proof}
Suppose $x\in\pdt(L)$ and suppose $C$ is the $\Theta$-class of~$x$.
If $z\in\pdt(L)$ has $z\covered x$ in $\pdt(L)$, let $C'$ be the $\Theta$-class of $z$.
Proposition~\ref{quot pidown} says that $C'\covered C$ in~$L/\Theta$.
Thus by Proposition~\ref{class cov}, there exists $a\covered_Lx$ with $\pdt(a)=z$.
If there exists $b\covered x$ in $L$ such that $z<\pdt(b)$, then $z<\pdt(b)<x$ in $\pdt(L)$, contradicting the assumption that $z\covered x$ in $\pdt(L)$.

Conversely, suppose $a\covered x$ in $L$ and there is no $b\covered x$ in $L$ such that $\pdt(a)<\pdt(b)$.
Proposition~\ref{meet cong order} says that $\pdt(a)\le\pdt(x)$.
Therefore $\pdt(a)<\pdt(x)=x$ because $x\in\pdt(L)$.
To conclude that $\pdt(a)\covered x$ in $\pdt(L)$, we need to show that for all $y\in\pdt(L)$ with $\pdt(a)\le y<x$, we have $\pdt(a)=y$. 
Given such a $y$, there exists $y'\in L$ with $y\le y'\covered x$, so that $\pdt(a)\le y=\pdt(y)\le\pdt(y')$.
Since there is no $b\covered x$ in $L$ with $\pdt(a)<\pdt(b)$, we conclude that $\pdt(a)=\pdt(y')$ and therefore $\pdt(a)=y$ as desired.
\end{proof}

An element of $L$ is \newword{join-irreducible} if it is not the join of the set of elements strictly below it or \newword{meet-irreducible} if it is not the meet of the set of elements strictly above it.
Since $L$ is finitary, an element is join-irreducible if and only if it covers exactly one element or meet-irreducible if and only if it is covered by exactly one element.
If $j$ is join-irreducible, we write $j_*$ for the element covered by~$j$.
If $m$ is meet-irreducible, we write $m^*$ for the element that covers~$m$.
We write $\JIrr(L)$ for the set of join-irreducible elements of $L$, and similarly $\MIrr(L)$.
The following corollary is an immediate consequence of Proposition~\ref{quot covers}.

\begin{corollary}\labelplus{quot ji}
Suppose $L$ is a finitary meet-semilattice and $\Theta$ is a meet-con\-gru\-ence on $L$.
An element $x\in\pdt(L)$ is join-irreducible as an element of $\pdt(L)$ if and only if $x\neq\0$ and $\{\pdt(a):a\covered_L x\}$ has a unique maximal element. 
\end{corollary}

\subsection{The lattice of meet-congruences}\label{Conmeet sec}
Each meet-congruence is in particular an equivalence relation, or equivalently a set partition.
The meet-congruences on a meet-semilattice are best understood when partially ordered under the usual order on set partitions.
(This order has already appeared in Proposition~\ref{quot partial} and Corollary~\ref{quot full}.)
Since we start with a finitary, possibly infinite, meet-semilattice $L$, we must consider the complete lattice of partitions of $L$ and notions like completely join-irreducible elements, etc.
Readers interested in finite meet-semilattices can safely ignore the words ``complete'' and ``completely'' throughout.

The \newword{partition lattice} of a set $U$ is the collection of set partitions of $U$, partially ordered by refinement order, with finer partitions lower in the order.
As usual, we will pass freely between set partitions and equivalence relations.
The partition lattice is a \newword{complete lattice}, meaning that any collection of set partitions, even if it is infinite, has a meet and a join.
The meet in the partition lattice is intersection of equivalence relations.
That is, given a set $U$ of equivalence relations, $x\equiv_{\Meet\!U}y$ if and only if $x\equiv_\Theta y$ for all $\Theta\in U$.
The join in the partition lattice is transitive closure of union of equivalence relations.
That is, given a set $U$ of equivalence relations, $x\equiv_{\Join\!U}y$ if and only if there exist elements $x=x_0,x_1,\ldots,x_k=y$ such that, for all $i=1,\ldots,k$, there exists $\Theta\in U$ such that $x_{i-1}\equiv_\Theta x_i$.

An element $j$ of a complete lattice is \newword{completely join-irreducible} if and only if $j$ is not the join of the set of elements strictly below $j$, or equivalently, there is a unique maximal element $j_*$ among the elements strictly below $j$.
(A completely join-irreducible element covers exactly one element, but the converse may fail:
In a non-finitary complete lattice, $j$ might cover exactly one element $j_*$ but there might there might exist an element $x\le j$ such that there does not exist $y$ with $x\le y\covered j$, and in that case $x\join j_*=j$.)
An element $m$ is \newword{completely meet-irreducible} if $m$ is not the meet of the set of elements strictly above $m$, or equivalently, there is a unique minimal element among the elements strictly above~$m$.

A \newword{complete sublattice} of a complete lattice is a subset that is closed under meets and joins of arbitrary sets.

\begin{figure}
\scalebox{0.8}{\includegraphics{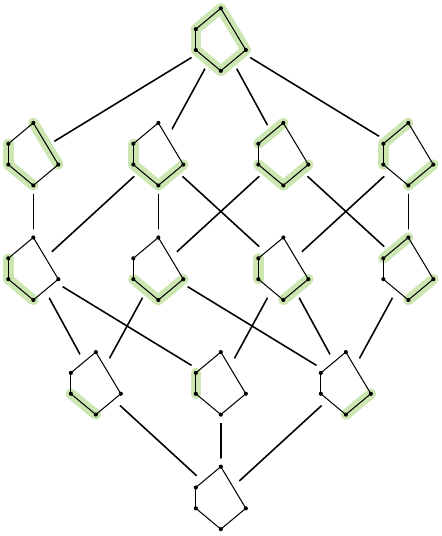}} \quad
\scalebox{0.8}{\includegraphics{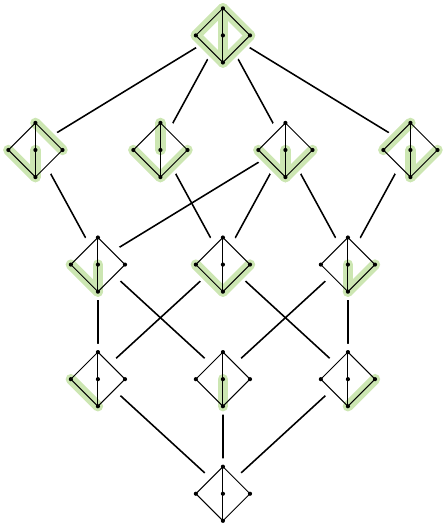}}
\caption{$\meetCon(\text{pentagon})$ and $\meetCon(M_3)$}
\label{con meet pentagon}
\end{figure}

The \newword{meet-congruence lattice} $\meetCon(L)$ of a meet-semilattice is the set of all meet-congruences of $L$, partially ordered as a subposet of the partition lattice of~$L$.
Figure~\ref{con meet pentagon} shows $\meetCon(L)$ in the case where $L$ is a pentagon lattice and in the case where $L$ is a $5$-element lattice often called $M_3$.
The study of meet-congruence lattices goes back at least to Papert~\cite{Papert}.
The more general notion of congruence lattices of universal algebras is older.
The standard terminology is to simply refer to the ``congruence lattice of a semilattice'', but since our meet-semilattices may be lattices, we prefer the term ``meet-congruence lattice'' for clarity.

\begin{proposition}\labelplus{meetCon sub}
Suppose $L$ is a meet-semilattice.
Then $\meetCon(L)$ is a complete lattice, and in fact a complete sublattice of the partition lattice of~$L$.
\end{proposition}

\begin{proof}
Suppose $U$ is a set of meet-congruences of~$L$.
It is enough to show that the meet and join of $U$ in the partition lattice are both meet-congruences. 

If $x\equiv_{\Meet\!U}y$, then $x\equiv_\Theta y$ for all $\Theta\in U$.
Thus for any $z$, we have $x\meet z\equiv_\Theta y\meet z$ for all $\Theta\in U$, so $x\meet z\equiv_{\Meet\!U} y\meet z$.
Thus $\Meet U$ is a meet-congruence.

If $x\equiv_{\Join\!U}y$, then there exists a sequence $x=x_0,\ldots,x_k=y$ such that, for all $i=1,\ldots,k$, there exists $\Theta_i\in U$ such that $x_{i-1} \equiv_{\Theta_i} x_i$.
For any $z \in L$, since each $\Theta_i$ is a meet-congruence, $x_{i-1} \meet z \equiv_{\Theta_i} x_i \meet z$ for all $i=1,\ldots,k$. 
Thus, $x \meet z \equiv_{\Join\!U} y \meet z$, and we conclude that $\Join U$ is a meet-congruence. 
\end{proof}

\begin{remark}\label{complete or not}
Recall that every meet-semilattice $L$ in this paper is assumed to be finitary.
When $L$ is infinite, the best characterization of meet-congruences of $L$ come from considering the complete lattice structure of $\meetCon(L)$, and specifically allowing infinite meets and joins and using notions such as completely join- and meet-irreducible elements.
(See Theorems~\ref{ji mc thm} and~\ref{mi mc thm}, below.)
However, although a finitary meet-semilattice is always a complete meet-semilattice \cite[Exercise~9.15]{regions9}, infinite meets are never necessary in $L$ and infinite joins never exist in $L$.
To see why, suppose $S\subseteq L$.
Let $y$ be any element of $S$.
Then $\Meet S=\Meet\set{y\meet s:s\in S}$.
But each $y\meet s$ is weakly below $y$ in $L$ so since $L$ is finitary, $\set{y\meet s:s\in S}$ is finite.
We have written the meet of $S$ as the meet of a finite set.
If $\Join S$ exists, then the set $\set{z\in L:z\le\Join S}$ is finite because $L$ is finitary, and thus $S$ is finite.
Since, in~$L$, all meets may as well be finite and all joins are finite, we never consider infinite meets or joins in $L$ and never use the adjective ``completely'' in connection with join- and meet-irreducible elements of~$L$.
\end{remark}

The following proposition restates the fact that $\meetCon(L)$ is a complete sublattice of the partition lattice of $L$, adding a convenient description of the join of meet-congruences in the case where $L$ is finitary.

\begin{proposition}\label{nicer sublat}
Suppose $L$ is a finitary meet-semilattice and suppose $U$ is a set of meet-congruences of $L$.
Let $x,y\in L$.
\begin{enumerate}[label=\bf\alph*., ref=\alph*]
\item \label{meet of mc}
$x\equiv y$ modulo $\Meet U$ if and only if $x\equiv_\Theta y$ for all $\Theta\in U$.
\item \label{join of mc}
$x\equiv y$ modulo $\Join U$ if and only if there exists a sequence $x=x_0,\ldots,x_k=y$ such that, for all $i=1,\ldots,k$, there exists $\Theta\in U$ such that $x_{i-1} \equiv_\Theta x_i$.
\item \label{join of mc nicer}
$x\equiv y$ modulo $\Join U$ if and only if there exists a sequence $x=x_0,\ldots,x_k=y$ such that, for all $i=1,\ldots,k$, either $x_{i-1}\covered x_i$ or $x_{i-1}\covers x_i$ and there exists $\Theta\in U$ such that $x_{i-1} \equiv_\Theta x_i$.
\end{enumerate}
\end{proposition}

\begin{proof}
Assertions~\ref{meet of mc} and~\ref{join of mc} are simply restatements of parts of Proposition~\ref{meetCon sub}.
Assertion~\ref{join of mc nicer} follows from Assertion~\ref{join of mc} because $L$ is finitary:
For any $\Theta\in\meetCon(L)$, Proposition~\ref{meet cong order} says that each $\Theta$-class $C$ has a unique minimal element.
Since $L$ is finitary, each element of $C$ is connected to the minimal element by a finite path in the Hasse diagram of $L$, within $C$.
Thus any two elements that are congruent modulo $\Theta$ are connected by a path in the Hasse diagram consisting of elements that are all congruent modulo $\Theta$.
\end{proof}

We conclude this section by pointing out that $\meetCon(L)$ is graded and describing its rank function.

\begin{proposition}\labelplus{meetCon covers}
Suppose $L$ is a finitary meet-semilattice.
If $\Theta\covered\Psi$ in $\meetCon(L)$, then $\pdt(L)\setminus\pidown^\Psi(L)$ has exactly one element.
\end{proposition}

As part of the proof of Proposition~\ref{meetCon covers}, we establish a useful lemma.
A \newword{downset} or \newword{order ideal} is a subset $I\in L$ such that if $y\in I$ and $x\le y$, then $x\in I$.
Define $\Theta_I$ to be the equivalence relation with $x \equiv_{\Theta_I} y$ if and only if $x, y \in I$ or $x = y \notin I$.

\begin{lemma} \label{meet_cong_order_ideals}
Suppose $L$ is a finitary meet-semilattice and let $I$ be a downset in~$L$.
Then $\Theta_I$ is a meet-congruence.
\end{lemma}
\begin{proof}
Each $\Theta_I$ class is either a singleton or is~$I$, and thus in either case is order-convex and has a unique minimal element, because $L$ is finitary.
Furthermore, for any $x\in L$, either $\pidown^{\Theta_I}(x)=\0$ or $\pidown^{\Theta_I}(x)=x$.
If $x\le y$ and $\pidown^{\Theta_I}(y)=\0$, then also $\pidown^{\Theta_I}(x)=\0$, because $I$ is a downset.  
We conclude by Proposition~\ref{meet cong order} that $\Theta_I$ is a meet-congruence.
\end{proof}

\begin{proof}[Proof of Proposition~\ref{meetCon covers}]
Suppose $\Theta\covered\Psi$ in $\meetCon(L)$.
Since $L$ is finitary, the set $\pdt(L)\setminus\pidown^\Psi(L)$ has a minimal element~$x$.   
Let $I=\set{z\in L:z\le x}$.
For $\Theta_I$ as in Lemma~\ref{meet_cong_order_ideals}, we see that $x$ is the unique element of $\pdt(L)$ that is not in $\pidown^{\Theta\join\Theta_I}(L)$.
Proposition~\ref{quot partial}.\ref{qp3} implies that $\Theta\covered\Theta\join\Theta_I$, and since also $x\not\in\pidown^\Psi(L)$, we conclude that $\Theta\join\Theta_I\le\Psi$.
The proposition follows.
\end{proof}

A finite poset $P$ is \newword{graded of rank $n$} if every maximal chain has exactly~$n$ cover relations.
In this case, there is a unique \newword{rank function} on $P$, a function $\rho:P\to\set{0,1,\ldots,n}$ such that $\rho(x)=0$ whenever $x$ is minimal in $P$ and ${\rho(x)+1=\rho(y)}$ whenever $x\covered y$.
The following corollary is an immediate consequence of Proposition~\ref{meetCon covers}.

\begin{corollary}\labelplus{graded}  
Suppose $L$ is a finite meet-semilattice.
Then $\meetCon(L)$ is graded of rank $|L|-1$ with rank function $\rho(\Theta)=|L\setminus\pdt(L)|$.
\end{corollary}

\subsection{Completely join-irreducible meet-congruences}\label{ji mc sec}
Here and in Section~\ref{mi mc sec}, we describe the completely join-irreducible and completely meet-irreducible meet-congruences (the completely join-irreducible and completely meet-irreducible elements of $\meetCon(L)$) combinatorially.
We will see that completely join-irreducible meet-congruences of $L$ are in bijection with cover relations in $L$ and completely meet-irreducible meet-congruences are in bijection with nontrivial elements of $L$.

It will be convenient to refer to cover relations in $L$ as \newword{edges} of $L$ (alluding to the Hasse diagram of~$L$).
We say that a meet-congruence $\Theta$ \newword{contracts} an edge $x\covered y$ if $x\equiv_\Theta y$.

Given an edge $a\covered b$, there exists a unique smallest meet-congruence in $\meetCon(L)$ contracting that edge.
This is the meet in $\meetCon(L)$ of all the meet-congruences having $a\equiv b$; since the meet in $\meetCon(L)$ is intersection of relations, this meet also has $a\equiv b$.
We write $\JIconm ab$ for this unique smallest meet-congruence.
Anticipating Theorem~\ref{ji mc thm}, this notation should be read as ``the completely join-irreducible meet-congruence specified by the edge $a\covered b$''.
We will prove the following theorem.

\begin{theorem} \labelplus{ji mc thm}
Suppose $L$ is a finitary meet-semilattice.
\begin{enumerate}[label=\bf\alph*., ref=\alph*]
\item\label{con bij}
The map sending an edge $a\covered b$ to the meet-congruence $\JIconm ab$ is a bijection from the set of edges of $L$ to the set of completely join-irreducible meet-congruences of~$L$.
\item\label{join_smallest_meet_cong}
If $\Theta \in \meetCon(L)$, then $\Theta$ is the join of the meet-congruences $\JIconm ab$ such that $a\covered b$ is an edge contracted by $\Theta$.
In symbols,
\[\Theta = \Join_{a \covered b, \ a \equiv_\Theta b} \JIconm ab.\]
\item\label{max below}
The unique maximal meet-congruence strictly below $\JIconm ab$ in $\meetCon(L)$ contracts every edge contracted by $\JIconm ab$ except $a\covered b$.
\end{enumerate}
\end{theorem}

\begin{remark}\label{more jis}
Theorem~\ref{ji mc thm} highlights behavior that is very different from the combinatorics of lattice congruences.
When $L$ is a finite lattice, the map sending an edge $a\covered b$ to the smallest lattice congruence contracting $a\covered b$ is a many-to-one map and restricts to a surjective map from edges of the form $j_*\covered j$, for~$j$ join-irreducible, to join-irreducible lattice congruences of~$L$.
(See, for example, \mbox{\cite[Proposition~9-5.14]{regions9}}.)
The lattice is called congruence uniform if the restriction is a bijection.  
The different behavior in Theorem~\ref{ji mc thm} means that no analog of congruence uniformity can be formulated for meet-semilattices in terms of join-irreducible meet-congruences.
\end{remark}

\begin{proposition}\labelplus{JIconm ab}
Suppose $L$ is a finitary meet-semilattice, let $a\covered b$ be an edge in $L$ and let $x\neq y\in L$.
Then $x\equiv y$ modulo $\JIconm ab$ if and only if $x,y\le b$ and $a\meet x=a\meet y$.
More specifically, if $x<y$ then $x\equiv y$ modulo $\JIconm ab$ if and only if $y\le b$ and $a\meet y\le x$.
\end{proposition}
\begin{proof}
Let $\Theta$ be the reflexive relation such that elements $x\neq y\in L$ have $x\equiv_\Theta y$ if and only if $x,y\le b$ and $a\meet x=a\meet y$.
Then $\Theta$ is also symmetric and transitive.  
Furthermore, $\Theta$ is a meet-congruence:
Suppose $x\equiv_\Theta y$, so that $x,y\le b$ and $a\meet x=a\meet y$, and take any $z\in L$.
Then $x\meet z\le b$ and $y\meet z\le b$.
Also $a\meet(x\meet z)=(a\meet x)\meet z=(a\meet y)\meet z=a\meet (y\meet z)$, and we have shown that $(x\meet z)\equiv_\Theta(y\meet z)$.

Certainly, $a\equiv_\Theta b$, because $a\le b$ and $a\meet a=a\meet b$.
Suppose some meet-congruence $\Psi$ has $a\equiv_\Psi b$.
Suppose also that $x,y\in L$ have $x,y\le b$ and $a\meet x=a\meet y$.
Then $x=b\meet x\equiv_\Psi a\meet x=a\meet y\equiv_\Psi b\meet y=y$.
We see that $\Theta\le\Psi$ in $\meetCon(L)$, and we conclude that $\Theta=\JIconm ab$.

If $x<y$, then the condition determining whether $x\equiv y$ modulo $\JIconm ab$ reduces to $y\le b$ and $a\meet y\le x$.
\end{proof}

\begin{corollary}\labelplus{JIconm quot}
Suppose $L$ is a finitary meet-semilattice and let $a\covered b$ be an edge in~$L$.
Then $\pidown^{\JIconm ab}(L)=(L\setminus[\0,b])\cup[\0,a]$.
\end{corollary}
\begin{proof}
Proposition~\ref{JIconm ab} implies that $(L\setminus[\0,b])\subseteq\pidown^{\JIconm ab}(L)$.
If $y\le a$, then then for all $x<y$, we have $a\meet y=y\not\le x$, so $y\in\pidown^{\JIconm ab}(L)$ by Proposition~\ref{JIconm ab}.
If $y\le b$ but $y\not\le a$, then Proposition~\ref{JIconm ab} says that $y>a\meet y\equiv y$, and thus $y\not\in\pidown^{\JIconm ab}(L)$.
\end{proof}

\begin{lemma}\labelplus{conab lemma}
Suppose $L$ is a finitary meet-semilattice and suppose $a\covered b$ and $c\covered d$ are edges. 
Then $\JIconm ab$ contracts $c\covered d$ if and only if $d\le b$ and $a\meet d\le c$.
If so and if $d<b$, then there exists $e\neq a$ with $d\le e\covered b$.
\end{lemma}
If $d=b$ in the lemma, then $a\meet d=a$, so the condition $a\meet d\le c$ is equivalent to $a=c$.

\begin{proof}
Proposition~\ref{JIconm ab} says that $\JIconm ab$ contracts $c\covered d$ if and only if $d\le b$ and $d\meet a\le c$.
Suppose $d<b$ and $d\meet a\le c$.
Since $d\meet a\le c\covered d$, in particular $d\not\le a$.
Therefore, there exists $e\neq a$ covered by $b$ such that $d\le e$.
\end{proof}

\begin{proof}[Proof of Theorem~\ref{ji mc thm}]
Write $\Psi$ for $\Join_{a \covered b, \ a \equiv_\Theta b} \JIconm ab$.
The definition of ${\JIconm ab}$ implies that ${\Theta \geq \JIconm ab}$ for all edges $a\covered b$ contracted by~$\Theta$, so $\Theta\ge\Psi$.
If $\Theta>\Psi$, then there exists a $\Theta$-class~$C$ that contains more than one $\Psi$-class.
Since $L$ is finitary and $C$ has a unique minimal element, $C$ is a connected subgraph of the Hasse diagram of $L$.
Thus there is a path in the Hasse diagram, entirely contained in $C$, that connects two $\Psi$-classes.
Along that path, there is an edge contracted by $\Theta$ but not by $\Psi$. 
This contradiction proves Assertion~\ref{join_smallest_meet_cong}.

Suppose $a\covered b$.
Lemma~\ref{meet_cong_order_ideals} says that there is a meet-congruence $\Theta_I$ whose only nontrivial class is the downset $I=\set{x\in L:x<b}$.
Lemma~\ref{conab lemma} implies that the meet-congruence $\JIconm ab\meet\Theta_I$ contracts every edge contracted by $\JIconm ab$ except the edge $a\covered b$.
By the definition of $\JIconm ab$, every meet-congruence strictly smaller than $\JIconm ab$ leaves the edge $a\covered b$ uncontracted.
Thus every meet-congruence strictly smaller than $\JIconm ab$ is weakly smaller than $\JIconm ab\meet\Theta_I$.
We conclude that $\JIconm ab$ is completely join-irreducible, and the unique maximal meet-congruence strictly below it is $\JIconm ab\meet\Theta_I$.
The latter fact is Assertion~\ref{max below}.

If $\Theta$ is completely join-irreducible, then it is strictly greater than the join of the set of elements strictly below it.
Thus, Assertion~\ref{join_smallest_meet_cong} implies that $\Theta$ is $\JIconm ab$ for some $a,b\in L$ with $a\covered b$.

Finally, suppose $a\covered b$ and $c\covered d$ are distinct edges of $L$.
If $\JIconm ab=\JIconm cd$, then in particular $c\covered d$ is contracted by $\JIconm ab$ and $a\covered b$ is contracted by $\JIconm cd$.
Lemma~\ref{conab lemma} says that $d<b$ and $b<d$.
By this contradiction, $\JIconm ab\neq\JIconm cd$.
We have proved Assertion~\ref{con bij}.
\end{proof}

\begin{corollary}\labelplus{meetCon atoms}
Suppose $L$ is a finitary meet-semilattice and $\Theta$ is a meet-con\-gru\-ence on $L$.
The following are equivalent.
\begin{enumerate}[label=\rm(\roman*), ref=(\roman*)]
\item\label{atom}
$\Theta$ is an atom of $\meetCon(L)$, meaning that $\Theta$ covers the meet-congruence whose classes are singletons.
\item\label{one edge}
$\Theta$ contracts exactly one edge of $L$.
\item\label{con ji}
$\Theta=\JIconm{j_*}j$ for some join-irreducible element $j$ of $L$.
\end{enumerate}
\end{corollary}
\begin{proof}
As a special case of Lemma~\ref{conab lemma}, we see that \ref{con ji} implies~\ref{one edge}.
Also, if \ref{one edge} holds then the one contracted edge constitutes the unique non-trivial $\Theta$-class, and \ref{atom} follows.
Finally, suppose \ref{atom} holds.
Then in particular, $\Theta$ is join-irreducible, so Theorem~\ref{ji mc thm} says that $\Theta$ is $\JIconm ab$ for some edge $a\covered b$.
If there exists $c\neq a$ with $c\covered b$, then since $a\equiv_\Theta b$, also $a\meet c\equiv_\Theta b\meet c=c$, so $\Theta$ contracts more edges than just $a\covered b$.
Now Theorem~\ref{ji mc thm} says that the unique meet-congruence covered by $\JIconm ab$ contracts every edge contracted by $\JIconm ab$ except $a\covered b$.
This contradiction to \ref{atom} implies that $(a,b)=(j_*,j)$ for some join-irreducible element~$j$.
\end{proof}

Given $\Theta\in\meetCon(L)$, write $\edges(\Theta)$ for the set of edges contracted by~$\Theta$.
Theorem~\ref{ji mc thm}.\ref{join_smallest_meet_cong} implies that a meet-congruence $\Theta$ is determined by $\edges(\Theta)$, and $\set{\JIconm ab:(a\covered b)\in\edges(\Theta)}$ is the full set of completely join-irreducible meet-congruences below~$\Theta$.
Thus $\Theta=\Join\set{\JIconm ab:(a\covered b)\in\edges(\Theta)}$.

We say that an edge $a\covered b$ \newword{meet-forces} an edge $c\covered d$ if every meet-congruence contracting the edge $a\covered b$ also contracts the edge $c\covered d$.
In other words, $\JIconm ab$ contracts the edge $c\covered d$, so that $\JIconm cd\le\JIconm ab$.
Forcing is a partial order on the set of edges of $L$.
Lemma~\ref{conab lemma} provides a tidy description of meet forcing on edges.

Suppose $\E$ is a subset of the set of edges of $L$.
Then $\E$ is \newword{closed under meet-forcing} if whenever $a\covered b$ is in $\E$ and $a \covered b$ meet-forces an edge $c \covered d$, the edge $c\covered d$ is also in $\E$.
Also,~$\E$ is \newword{transitively closed} if whenever $a\covered b$ is an edge of $L$ and $a=a_1,a_2,\ldots,a_k=b$ is a sequence of elements of $L$ such that, for all $i=1,\ldots,k$, either $a_{i-1}\covered a_i$ or $a_{i-1}\covers a_i$ is an edge in $\E$, then $a\covered b$ is also an edge in $\E$.

\begin{proposition}\labelplus{vague characterization} 
Suppose $L$ is a finitary meet-semilattice and $\E$ is a subset of the set of edges of $L$.
There exists a meet-congruence $\Theta$ with $\edges(\Theta)=\E$ if and only if $\E$ is closed under meet-forcing and transitively closed.
\end{proposition}
\begin{proof}
One direction is easy:
If $\Theta$ is a meet-congruence with $\edges(\Theta)=\E$, then $\E$ is closed under meet-forcing by the definition of meet-forcing and transitively closed because $\Theta$ is a transitive relation.
Conversely, suppose $\E$ is closed under meet-forcing and transitively closed.
Define $\Theta$ to be the meet-congruence $\Join_{(a \covered b)\in\E}\JIconm ab$.
This is the transitive closure of the union of the relations $\JIconm ab$ for $(a \covered b)\in\E$.
For each $(a \covered b)\in\E$, define $\Psi_{a,b}$ to be the equivalence relation whose only nontrivial equivalence class is $\set{a,b}$.
(These equivalence relations need not be meet-congruences.)
Since $\E$ is closed under meet-forcing, $\Theta$ is also the transitive closure of the union of the relations $\Psi_{a,b}$ for $(a \covered b)\in\E$.
Since $\E$ is transitively closed, the transitive closure of the union of the $\Psi_{a,b}$ contracts the edges in $\E$ and no other edges of $L$.
\end{proof}

The following corollary is immediate from Proposition~\ref{vague characterization} and the definition of the meet and join in $\meetCon(L)$.

\begin{corollary}\labelplus{meet and join of edges}
Suppose $L$ is a finitary meet-semilattice and $U$ is a nonempty set of meet-congruences on~$L$.
\begin{enumerate}[label=\bf\alph*., ref=\alph*]
\item
The set of edges contracted by $\Meet U$ is $\bigcap_{\Theta\in U}\edges(\Theta)$.
\item
The set of edges contracted by $\Join U$ is the smallest transitively closed set of edges containing $\bigcup_{\Theta\in U}\edges(\Theta)$.
\end{enumerate}
\end{corollary}

Usually, there exist sets of completely join-irreducible meet-congruences joining to~$\Theta$ that are smaller than $\set{\JIconm ab:(a\covered b)\in\edges(\Theta)}$.
We say that $\Theta$ is \newword{generated} by a set of completely join-irreducible meet-congruences when these meet-congruences join to $\Theta$.
By extension, we say that $\Theta$ is \newword{generated} by contracting a set $\E$ of edges if $\Theta$ is the smallest meet-congruence on~$L$ that contracts all edges in $\E$.

\begin{remark}\label{meetgen harder}
When $L$ is finite, there is a minimal generating set for $\Theta$, consisting of the edges that are maximal in the meet-forcing order on edges.
Our experience with the examples in this paper and in \cite{mformeet,fanmeet} suggests that it is often difficult to explicitly describe minimal generating sets for meet-congruences that appear ``in nature''.
However, we have had better success in describing meet-congruences as meets of completely meet-irreducible meet-congruences, in the sense of Section~\ref{mi mc sec}.

There may not be a minimal generating set for $\Theta$ when $L$ is infinite.
For example, if $L$ the product of a two-element chain $a\covered b$ with is the set of natural numbers with the usual partial order, consider the meet-congruence $\Theta$ that contracts only the edges $(a,n)\covered(b,n)$ for all natural numbers $n$.
For all $m<n$, the edge $(a,n)\covered(b,n)$ meet-forces the edge $(a,m)\covered(b,m)$.
In this case, a subset of $\edges(\Theta)$ generates $\Theta$ if and only if the subset is infinite.
\end{remark}

\subsection{Completely meet-irreducible meet-congruences}\label{mi mc sec}
Suppose ${x\in L\setminus\set{\0}}$.
We will prove in Theorem~\ref{mi mc thm} that there is a unique largest meet-congruence with the property that $x$ is the bottom element of its meet-congruence class.
We write $\MIconm(x)$ for this meet-congruence.
In other words, $\MIconm(x)$ is the coarsest (largest) meet-congruence $\Theta$ with $x\in\pdt(L)$, or equivalently, the coarsest meet-congruence $\Theta$ having $z\not\equiv x$ for all $z\in L$ with $z\covered x$.  
In light of Theorem~\ref{mi mc thm}, we should read the notation $\MIconm(x)$ as ``the completely meet-irreducible meet-congruence specified by $x$''.
Part of the theorem is \cite[Theorem~1]{FreeseNation}.

\begin{theorem}\labelplus{mi mc thm}
Suppose $L$ is a finitary meet-semilattice.
\begin{enumerate}[label=\bf\alph*., ref=\alph*]
\item\label{uncon}  
If $x\in L\setminus\set{\0}$, the set $\sett{\Theta\in\meetCon(L):x=\pdt(x)}$ has a unique maximal element $\MIconm(x)$.
\item\label{2 classes}
Each meet-congruence $\MIconm(x)$ has exactly two classes, $\set{z\in L:z\ge x}$ and $\set{z\in L:z\not\ge x}$.
\item\label{mi mc bij}
The map sending $x$ to $\MIconm(x)$ is a bijection from $L\setminus\set{\0}$ to the set of completely meet-irreducible meet-congruences of~$L$.
\item\label{mi coatom}
A meet-congruence is completely meet-irreducible in~$\meetCon(L)$ if and only if it is a coatom of~$\meetCon(L)$.
\item\label{meet of mi}
If $\Theta\in\meetCon(L)$, then 
\[\Theta=\Meet_{x\in\pdt(L)\setminus\set{\0}}\MIconm(x).\]
\item\label{better meet of mi}
If $\Theta\in\meetCon(L)$, then 
\[\Theta=\Meet_{x\in\JIrr(\pdt(L))}\MIconm(x).\]
\item\label{minimal meet of mi}
If $\Theta\in\meetCon(L)$, then $\sett{\MIconm(x):x\in\JIrr(\pdt(L))}$ is the unique minimal set of completely meet-irreducible meet-congruences whose meet is~$\Theta$.  
\item\label{max not contracting edges}
If $\Theta\in\meetCon(L)$, then $\Theta$ is the unique largest meet-congruence in $\meetCon(L)$ that does not contract any edges $(a\covered b)$ such that $b\in\JIrr(\pdt(L))$.
\end{enumerate}
\end{theorem}

Before proving Theorem~\ref{mi mc thm}, we make some extensive remarks.

\begin{remark}\label{bispatial}
A lattice is \newword{bi-spatial} if every element is a join of completely join-irreducible elements and a meet of completely meet-irreducible elements.
Theorems~\ref{ji mc thm} and~\ref{mi mc thm} combine to show that $\meetCon(L)$ is bi-spatial.
\end{remark}

\begin{remark}\label{no cong unif}
Proposition~\ref{vague characterization} is important precisely because the poset of completely join-irreducible meet-congruences might be complicated, and meet-forcing of edges offers some insight.
On the other hand, Theorem~\ref{mi mc thm}.\ref{mi coatom} means that the situation is completely different for meet-irreducible meet-congruences, because the poset of completely meet-irreducible meet-congruences is an antichain.
Thus, to understand meet-congruences as meets of completely meet-irreducible meet-congruences, instead of looking for maximal elements in something like a ``forcing order'', we find a minimal set under containment, as in Theorem~\ref{mi mc thm}.\ref{minimal meet of mi}.
\end{remark}

\begin{remark}\label{Knauer}
Theorem~\ref{mi mc thm}.\ref{minimal meet of mi} establishes that for every element $\Theta\in\meetCon(L)$, there is a unique inclusion-minimal set of completely meet-irreducible meet-con\-gru\-ences whose meet is~$\Theta$.
A finite lattice with this property is called \newword{upper locally distributive} or \newword{join-distributive}), and this property is equivalent to the property that the lattice is upper semimodular and meet-semidistributive.
(See for example \cite[Theorem~17]{Duquenne} and the citations therein or \cite[Section~1]{AGT}.)
Knauer~\cite{Knauer thesis} proved a characterization of upper locally distributive lattices analogous to Dilworth's Theorem characterizing finite distributive lattices (sometimes called the Fundamental Theorem of Finite Distributive Lattices).
Given a finite upper locally distributive lattice, Knauer's characterization takes the set of join-irreducible elements, partially ordered as a subposet of the lattice, and decomposes it into antichains in a specific way, with one antichain $A_m$ for each meet irreducible element $m$.
Given a downset $I$ in the poset of join-irreducible elements, the \newword{fingerprint} of the downset is the set of antichains $A_m$ that intersect~$I$.
One direction of \cite[Theorem~1.2.24]{Knauer thesis} is that the upper locally distributive lattice is isomorphic to the set of all fingerprints of downsets, partially ordered by inclusion.

We can carry out this construction for $\meetCon(L)$, even when $L$ is not finite.
Theorem~\ref{ji mc thm} says that the poset of join-irreducible meet-congruences is the meet-forcing order on edges of $L$.
The decomposition of the meet-forcing order into antichains indexed by meet-irreducible meet-congruences, given in \cite[Section~1.2]{Knauer thesis} becomes the following:
The antichain associated to a meet-irreducible meet-congruence $\MIconm(x)$ is the set of edges $z\covered x$.
Given any set $\E$ of edges of $L$ closed under meet-forcing but not necessarily closed under transitive closure (or in other words, given an order ideal in the meet-forcing order on edges), the fingerprint of $\E$ is the set of elements of $L\setminus\set\0$ that are not bottom elements of their classes in the meet-congruence generated by contracting the edges~$\E$.
This meet-congruence is the meet of the meet-irreducible meet-congruences in the complement of the fingerprint.
We recover the fact that $\meetCon(L)$ is isomorphic to the inclusion order on fingerprints.
\end{remark}       

\begin{remark}\label{max not contracting}
Theorem~\ref{mi mc thm}.\ref{max not contracting edges} identifies a given meet-congruence as the largest meet-congruence not contracting some set of edges.
One might therefore be interested in the largest meet-congruence not contracting one given edge.
However, this notion is not well defined.
For example, in the pentagon example of Figure~\ref{con meet pentagon}, there are three distinct meet-congruences that are maximal with respect to not contracting the top-right edge of the pentagon.
In the case of lattice congruences, the analogous notion is well defined and important:  
For any edge in a finite lattice, the largest lattice congruence not contracting that edge is meet-irreducible, and all meet-irreducible lattice congruences arise in that way.
The corresponding statement for meet-congruences of a finitary meet-semilattice is that for every $y\in L\setminus\set{\0}$, the meet-irreducible meet-congruence $\MIconm(y)$ is the largest meet-congruence not contracting any edge of the form $x\covered y$.
\end{remark}

\begin{remark}\label{ji sets not coincide}
We emphasize that in Assertions~\ref{better meet of mi},~\ref{minimal meet of mi}, and~\ref{max not contracting edges} of Theorem~\ref{mi mc thm}, the set $\JIrr(\pdt(L))$ is the set of elements of $\pdt(L)$ that are join-irreducible as elements of $\pdt(L)$, \emph{not} the set of join-irreducible elements of $L$ that are in $\pdt(L)$.
Later, in Theorem~\ref{ji sets coincide}, we will consider the case where these two sets coincide.
\end{remark}

\begin{proof}[Proof of Theorem~\ref{mi mc thm}]
Let $\Psi=\Join\sett{\Theta\in\meetCon(L):x=\pdt(x)}$.
We need to show that $x \in \pi_\downarrow^\Psi(L)$, that is, there does not exist $z \in L$ such that $z \covered x$ and $z\equiv_\Psi x$.
Suppose to the contrary that such a $z$ exists.
Proposition~\ref{nicer sublat}.\ref{join of mc nicer} says that there exists a sequence $z=z_0,z_1,\ldots,z_k=x$ such that, for all $i=1,\ldots,k$, either $z_{i-1}\covered z_i$ or $z_{i-1}\covers z_i$ and there exists a meet-congruence $\Theta_i$ such that $x \in \pi_\downarrow^{\Theta_i}(L)$ and has $z_i \equiv_{\Theta_i}z_{i-1}$. 
Since $z\not\ge x$, there exists $j\in\set{1,\ldots,k}$ such that $z_{j-1}\not\ge x$ but $z_j\ge x$.
Then $x= x \meet z_j \equiv_{\Theta_j} x \meet z_{j-1} < x$, contradicting the fact that $x \in \pi_\downarrow^{\Theta_j}(L)$.
We conclude that $x \in \pi_\downarrow^\Psi(L)$, so $\Psi$ is the desired meet-congruence $\MIconm(x)$, and we have proved Assertion~\ref{uncon}.

We next check that the equivalence relation $\Theta$ whose classes are $\set{z\in L:z\ge x}$ and $\set{z\in L:z\not\ge x}$ is meet-congruence.
These classes are order-convex and have bottom elements $x$ and $\0$ respectively.
To see that $\pdt$ is order-preserving, we need only rule out the case where $a\le b$ but $\pdt(a)=x$ while $\pdt(b)=\0$.
But this would mean that $x\le a\le b\not\ge x$, which is absurd.
The only meet-congruence (and indeed the only equivalence relation) strictly above $\Theta$ is the equivalence relation with one class (the top element of $\meetCon(L)$).
Since $x \in \pdt(L)$, $\Theta$ is the largest meet-congruence such that $x$ is the bottom element of its meet-congruence class.
In other words, $\Theta=\MIconm(x)$.
We have shown that $\MIconm(x)$ is completely meet-irreducible, is a coatom of $\meetCon(L)$, and has exactly two classes, namely $\set{z\in L:z\ge x}$ and $\set{z\in L:z\not\ge x}$.
The latter fact is Assertion~\ref{2 classes}.
It follows immediately from the description of these classes that the map $x\mapsto\MIconm(x)$ is one-to-one.

To complete the proof of Assertion~\ref{mi mc bij}, it remains to show that every completely meet-irreducible meet-congruence is $\MIconm(x)$ for some $x\in L\setminus\set{\0}$.
Suppose $\Theta$ is a completely meet-irreducible meet-congruence.
There is exactly one element covering $\Theta$ in $\meetCon(L)$, so in particular, there is an element of $L\setminus\set{\0}$ that is the bottom element of its $\Theta$-class.
Since $L$ is finitary, the set $\pdt(L)\setminus\set{\0}$ has a minimal element~$x$.
Taking $I=\set{z\in L:z\le x}$ and $\Theta_I$ as in Lemma~\ref{meet_cong_order_ideals}, then since no element strictly below $x$ is in $\pdt(L)\setminus\set{\0}$, we see that $\Theta\covered\Theta\join\Theta_I$.
If $x'$ is a different minimal element of $\pdt(L)\setminus\set{\0}$, then for $I'=\set{z\in L:z\le x'}$, we also have $\Theta\covered\Theta\join\Theta_{I'}$.
Thus $\Theta=(\Theta\join\Theta_I)\meet(\Theta\join\Theta_{I'})$.
Since $\Theta$ is completely meet-irreducible, we conclude that $\pdt(L)\setminus\set{\0}$ has a unique minimal element.

Take $x$ to be the unique minimal element of $\pdt(L)\setminus\set{\0}$ and $I=\set{z\in L:z\le x}$.
No element $z\in L$ with $z\not\ge x$ is in $\pdt(L)\setminus\set{\0}$, so $\set{z\in L:z\not\ge x}$ is contained in the $\Theta$-class of~$\0$.
In fact, $\set{z\in L:z\not\ge x}$ is the entire $\Theta$-class of~$\0$, because if this $\Theta$-class contains some element $y\ge x$, the order-convexity of the $\Theta$-class of $\0$ would contradict the fact that $x=\pdt(x)$.
Now if $\Theta\neq\MIconm(x)$, then the meet-congruence $\Theta\join\Theta_I$ has at least one element $z>x$ such that $z$ is the bottom element of its $(\Theta\join\Theta_I)$-class.
(An element $z>x$ is the bottom element of its $(\Theta\join\Theta_I)$-class if and only if it is the bottom element of its $\Theta$-class.)
Since every element $z\le x$ has $\pdt(z)=\0$,
we see that $\Theta=(\Theta\join\Theta_I)\meet\MIconm(x)$, and since $\Theta$ is completely meet-irreducible, we conclude that $\Theta=\MIconm(x)$.  
This completes the proof of Assertion~\ref{mi mc bij}.

We have seen that every meet-congruence of the form $\MIconm(x)$ is a coatom of $\meetCon(L)$.
Thus by Assertion~\ref{mi mc bij}, every completely meet-irreducible meet-congruence is a coatom of $\meetCon(L)$.
Since a coatom must also be completely meet-irreducible, we have proved Assertion~\ref{mi coatom}.

Now let $\Theta$ be an arbitrary meet-congruence of~$L$ and let $\Psi$ be the meet-congruence $\Meet_{x\in\pdt(L)\setminus\set{\0}}\MIconm(x)$.
Since $\MIconm(x)$ is the largest meet-congruence such that~$x$ is the bottom element of its meet-congruence class, if $x\in\pdt(L)\setminus\set{\0}$ then $\MIconm(x)\ge\Theta$.
Thus $\Theta\le\Psi$.
If $\Theta<\Psi$, then there exists $x\in\pdt(L)\setminus\set{\0}$ such that $\pidown^\Psi(x)<x$, which contradicts the definition of $\Psi$ as the meet of all meet-congruences $\MIconm(x)$ such that $x\in\pdt(L)\setminus\set{\0}$.
This contradiction proves that $\Theta=\Psi$, which is Assertion~\ref{meet of mi}.

Continuing with $\Theta$ an arbitrary meet-congruence of~$L$, the quotient $\pdt(L)$ is a finitary meet-semilattice.
Thus, for every element $x\in\pdt(L)$, the downset of $x$ in $\pdt(L)$ is a finite lattice.
In particular, $x$ is the join, in $\pdt(L)$, of the elements of below it in $\pdt(L)$ that are join-irreducible in $\pdt(L)$.

For any meet-congruence $\Theta'$, Proposition~\ref{quot partial}.\ref{qp1} says that the set $\pidown^{\Theta'}(L)\setminus\set{\0}$ is a partial join-sublattice of $L$.
Thus, since every element of $\pdt(L)$ is the join of the elements of $\JIrr(\pdt(L))$ that are below it, if all the elements of $\JIrr(\pdt(L))$ are in $\pidown^{\Theta'}(L)$, then all the elements of~$\pdt(L)$ are in $\pidown^{\Theta'}(L)$.
We conclude that $\Meet_{x\in\JIrr(\pdt(L))}\MIconm(x)$ equals $\Meet_{x\in\pdt(L)\setminus\set{\0}}\MIconm(x)$.
This is Assertion~\ref{better meet of mi}.
Finally, if $S$ is a subset of $L$ that does not contain $\JIrr(\pdt(L))$, then the smallest partial join-sublattice of $L$ containing $S$ (the set of finite joins of elements of $S$) also does not contain $\JIrr(\pdt(L))$.
Therefore, any set $\sett{\MIconm(x):x\in S}$ whose meet is $\Theta$ must have $S\supseteq\JIrr(\pdt(L))$.
This is Assertion~\ref{minimal meet of mi}. 

Assertion~\ref{max not contracting edges} follows from Assertion~\ref{better meet of mi} because each $\MIconm(b)$ is the largest meet-congruence such that $\pdt(b)=b$, or in other words, the largest meet-congruence that does not contract any edge of the form $a\covered b$.
\end{proof}

We emphasized in Remark~\ref{ji sets not coincide} that the set $\JIrr(\pdt(L))$ appearing in Assertions~\ref{better meet of mi} and~\ref{minimal meet of mi} is the set of elements of $\pdt(L)$ that are join-irreducible as elements of $\pdt(L)$ rather than the set of join-irreducible elements of $L$ that are in $\pdt(L)$.
We now consider the case where these two sets actually coincide.

\begin{theorem}\labelplus{ji sets coincide}
Suppose $L$ is a finitary meet-semilattice and $\Theta$ is a meet-con\-gru\-ence on $L$.
The following are equivalent.
\begin{enumerate}[label=\rm(\roman*), ref=(\roman*)]
\item\label{2 ji}
$\JIrr(\pdt(L))=\JIrr(L)\cap\pdt(L)$.
\item\label{covers separate}
If $x\in\pdt(L)\setminus\set{\0}$ and $x$ covers more than one element in $L$, then the set ${\sett{\pdt(a):a\covered_Lx}}$ has least two distinct maximal elements.
\item\label{JIrrL meet of mi}
The set $\sett{\MIconm(x):x\in\JIrr(L)\cap\pdt(L)}$ is the unique minimal set of completely meet-irreducible meet-congruences whose meet is $\Theta$.  
\end{enumerate}
\end{theorem}
\begin{proof}
The equivalence of~\ref{2 ji} and~\ref{JIrrL meet of mi} is Theorem~\ref{mi mc thm}.\ref{minimal meet of mi}.
Proposition~\ref{quot covers} implies that $\JIrr(L)\cap\pdt(L)\subseteq\JIrr(\pdt(L))$.
Proposition~\ref{quot covers} also implies that $x\in\JIrr(\pdt(L))\setminus(\JIrr(L)\cap\pdt(L))$ if and only if $x\in\pdt(L)$ is not join-irreducible in $L$ and $\{\pdt(a):a\covered_Lx\}$ has a unique maximal element.  
Thus~\ref{2 ji} and~\ref{covers separate} are equivalent.
\end{proof}

If $L$ is a finite lattice and $\Theta$ is a lattice congruence on $L$ (versus just a meet-congruence), then \cite[Proposition~9-5.11]{regions9} says that $\JIrr(\pdt(L))=\JIrr(L)\cap\pdt(L)$.
Thus we have the following corollary of Theorem~\ref{ji sets coincide}.

\begin{corollary}\labelplus{lattice nice meet}
Suppose $L$ is a finite lattice and $\Theta$ is a lattice congruence on~$L$.
Then $\sett{\MIconm(x):x\in\JIrr(L)\cap\pdt(L)}$ is the unique minimal set of completely meet-irreducible meet-congruences whose meet in $\meetCon(L)$ is $\Theta$.  
\end{corollary}

In Section~\ref{ji mc sec}, we described a meet-congruence in terms of a set of contracted edges, and specifically in Corollary~\ref{meet and join of edges} we described the meet and join in $\meetCon(L)$ in terms of sets of contracted edges.
Here, we have described a meet-congruence in terms of the set of bottom elements of its meet-congruence classes, and we now give an analog of Corollary~\ref{meet and join of edges}.

\begin{corollary}\labelplus{meet and join of uncontracted}
Suppose $L$ is a finitary meet-semilattice and $U$ is a nonempty set of meet-congruences on~$L$.
\begin{enumerate}[label=\bf\alph*., ref=\alph*]
\item\label{meet of uncontracted}
$\pidown^{\meet U}(L)$ is the smallest partial join-sublattice of $L$ containing $\bigcup_{\Theta\in U}\pdt(L)$.
\item\label{join of uncontracted}
$\pidown^{\join U}(L)=\bigcap_{\Theta\in U}\pdt(L)$.
\end{enumerate}
\end{corollary}
\begin{proof}
Proposition~\ref{quot partial}.\ref{qp3} immediately implies Assertion~\ref{meet of uncontracted}.
Proposition~\ref{quot partial}.\ref{qp3} also immediately implies that $\pidown^{\meet U}(L)$ is the largest partial join-sublattice of $L$ that is contained in $\bigcap_{\Theta\in U}\pdt(L)$.
But $\bigcap_{\Theta\in U}\pdt(L)$ itself if a partial join-sublattice because each $\pdt(L)$ is.
\end{proof}

Suppose $U$ is a nonempty set of meet-congruences on~$L$.
We consider the minimal set of completely meet-irreducible meet-congruences whose meet is $\Meet U$ and the minimal set of completely meet-irreducible meet-congruences whose meet is $\Join U$.
Theorem~\ref{mi mc thm}.\ref{minimal meet of mi} implies that 
\[\Meet U=\Meet\Bigl(\bigcup_{\Theta\in U}\!\sett{\MIconm(x):x\in\JIrr(\pdt(L))}\Bigr),\] 
but this is typically not the minimal set of completely meet-irreducible meet-congruences whose meet is $\Meet U$.  
For example, let $U$ to be the set consisting of the first three coatoms, counting left to right, in $\meetCon(\text{pentagon})$ shown in Figure~\ref{con meet pentagon}.
Since the meet-congruence $\Meet U$ is also the meet of first and third coatoms, $\bigcup_{\Theta\in U}\!\sett{\MIconm(x):x\in\JIrr(\pdt(L))}$ is not the minimal set of completely meet-irreducible meet-congruences whose meet is $\Meet U$.
The situation for $\Join U$ is even worse.  
Starting with $\Theta=\Meet\sett{\MIconm(x):x\in\JIrr(\pdt(L))}$ for each $\Theta\in U$, one might hope to write $\Join U$ as $\Meet\Bigl(\bigcap_{\Theta\in U}\sett{\MIconm(x):x\in\JIrr(\pdt(L))}\Bigr)$, but in general, this is not possible.
As a worst case, it is easy to find small examples such that ${\bigcap_{\Theta\in U}\sett{\MIconm(x):x\in\JIrr(\pdt(L))}}$ is empty even though $\Join U$ is not the meet-congruence with one class. 
For example, let $U$ be the set consisting of the following two meet-congruences in $\meetCon(\text{pentagon})$: the meet of first and third coatoms, and the meet of second and fourth coatoms.
We see that $\Join U$ is the second coatom in $\meetCon(\text{pentagon})$, however, ${\bigcap_{\Theta\in U}\sett{\MIconm(x):x\in\JIrr(\pdt(L))}}$ is empty.
Surprisingly, the situation is much nicer when the meet-congruences in question have the equivalent properties of Theorem~\ref{ji sets coincide}.

\begin{corollary}\labelplus{special meet and join of uncontracted}
Suppose $L$ is a finitary meet-semilattice and $U$ is a nonempty set of meet-congruences on~$L$ such that $\JIrr(\pdt(L))=\JIrr(L)\cap\pdt(L)$ for all $\Theta\in U$.
\begin{enumerate}[label=\bf\alph*., ref=\alph*]
\item\label{special meet of uncontracted}
$\JIrr(\pidown^{\Meet U}(L))=\JIrr(L)\cap\pidown^{\Meet U}(L)$ and $\bigcup_{\Theta\in U}\sett{\MIconm(x):x\in\JIrr(\pdt(L))}$ is the unique minimal set of completely meet-irreducible meet-congruences whose meet in $\meetCon(L)$ is $\Meet U$.
\item\label{special join of uncontracted}
Suppose also that $\JIrr(\pidown^{\Join U}(L))=\JIrr(L)\cap\pidown^{\Join U}(L)$.
Then the intersection $\bigcap_{\Theta\in U}\sett{\MIconm(x):x\in\JIrr(\pdt(L))}$ is the unique minimal set of completely meet-irreducible meet-congruences whose meet in $\meetCon(L)$ is $\Join U$.
\end{enumerate}
\end{corollary}
\begin{proof}
Since $\JIrr(\pdt(L))=\JIrr(L)\cap\pdt(L)$ for all $\Theta\in U$, every element of the set $\bigcup_{\Theta\in U}\JIrr(\pdt(L))$ is join-irreducible in $L$ and thus join-irreducible in $\pidown^{\Meet U}(L)$.
Therefore $\bigcup_{\Theta\in U}\sett{\MIconm(x):x\in\JIrr(\pdt(L))}$ is the minimal set of completely meet-irreducible meet-congruences whose meet is $\Meet U$. 

If $\JIrr(\pidown^{\Join U}(L))=\JIrr(L)\cap\pidown^{\Join U}(L)$, then $\JIrr(\pidown^{\Join U}(L))=\JIrr(L)\cap\bigcap_{\Theta\in U}\pdt(L)$ by Corollary~\ref{meet and join of uncontracted}.\ref{join of uncontracted}, so
\[\JIrr(\pidown^{\Join U}(L))=\bigcap_{\Theta\in U}\bigl(\JIrr(L)\cap\pdt(L)\bigr)=\bigcap_{\Theta\in U}\JIrr(\pdt(L)).\]
Theorem~\ref{mi mc thm}.\ref{minimal meet of mi} completes the proof.
\end{proof}

In the special case when $L$ is a finite lattice, we have a simpler statement than Corollary~\ref{special meet and join of uncontracted}, which is true because every lattice congruence $\Theta$ of a finite lattice has $\JIrr(\pdt(L))=\JIrr(L)\cap\pdt(L)$ and because the meet in the lattice of lattice congruences is the same as the meet in $\meetCon(L)$.

\begin{corollary}\labelplus{lattice meet and join of uncontracted}
Suppose $L$ is a finite lattice and $U$ is a nonempty set of lattice congruences on~$L$.
\begin{enumerate}[label=\bf\alph*., ref=\alph*]
\item\label{lattice meet of uncontracted}
$\bigcup_{\Theta\in U}\sett{\MIconm(x):x\in\JIrr(\pdt(L))}$ is the unique minimal set of completely meet-irreducible meet-congruences whose meet in $\meetCon(L)$ is $\Meet U$.
\item\label{lattice join of uncontracted}
$\bigcap_{\Theta\in U}\sett{\MIconm(x):x\in\JIrr(\pdt(L))}$ is the unique minimal set of completely meet-irreducible meet-congruences whose meet in $\meetCon(L)$ is $\Join U$.
\end{enumerate}
\end{corollary}

\subsection{Meet-congruences and semidistributivity}\label{semid sec}  
A meet-semilattice $L$ is \newword{meet-semidistributive} if and only if it satisfies the following condition for any elements $x,y,z\in L$:
If $x\meet y=x\meet z$ and $y\join z$ exists, also $x\meet(y\join z)=x\meet y$.
Thus a lattice is meet-semidistributive if $x\meet y=x\meet z$ implies $x\meet(y\join z)=x\meet y$.
Therefore, a meet-semilattice $L$ is meet-semidistributive if and only if every interval in $L$ is a meet-semidistributive lattice.

A meet-semilattice is \newword{join-semidistributive} if and only if it satisfies the following condition for any elements $x,y,z\in L$:
If $x\join y$ and $x\join z$ exist and are equal, then $x\join(y\meet
z)$ exists and equals $x\join y$.
A meet-semilattice is \newword{semidistributive} if it is both meet-semidistributive and join-semidistributive.

\begin{proposition}\labelplus{m-sd JIcon}
Suppose $L$ is a finitary meet-semidistributive meet-semilattice and $a\covered b$ in $L$.
Every meet-congruence class of the completely join-irreducible meet-congruence $\JIconm ab$ is an interval.
\end{proposition}

\begin{proof}
Let $\Theta=\JIconm ab$. 
Proposition~\ref{JIconm ab} implies that each non-singleton $\Theta$\nobreakdash-class is contained in $[\0,b]$, so it has a maximal element.
Suppose $x$ and $y$ are distinct maximal elements of some $\Theta$-class.  
Proposition~\ref{JIconm ab} says that $a\meet x=a\meet y$. 
Since $b$ is an upper bound for $x$ and $y$, the join $x\join y$ exists, so meet-semidistributivity says that $a\meet(x\join y)=a\meet x$.
By Proposition~\ref{JIconm ab} again, $x\join y$ is in the $\Theta$-class of~$x$ and~$y$, contradicting the supposition that $x$ and $y$ are distinct maximal elements of their $\Theta$-class.  
We see that every $\Theta$ class has a unique maximal element.
\end{proof}

\begin{remark}\label{not all intervals}
Proposition~\ref{m-sd JIcon} does not mean that every meet-congruences on a meet-semidistributive meet-semilattice has the property that its classes are intervals.
For example, even though the pentagon lattice is semidistributive, it admits meet-congruences whose classes are not intervals.
(See the left picture in Figure~\ref{con meet pentagon}.)
A meet-congruence is the \emph{join} of meet-congruences of the form $\JIconm ab$, but the join of meet-congruences does not preserve the property that classes are intervals.
Rather, it is the \emph{meet} of meet-congruences that would preserve the property that classes are intervals.
\end{remark}

A \newword{join representation} of an element $x$ in a meet-semilattice $L$ is a valid expression $x=\Join S$ (or in other words, $\Join S$ exists in $L$ and equals~$x$).
It is \newword{irredundant} if there is no proper subset $S'\subsetneq S$ such that $x=\Join S'$.
If $x=\Join S$ is an irredundant join representation, then $S$ in an antichain in $L$.
There is a natural partial order on antichains that sets $S\ll T$ if the smallest downset of $L$ containing $S$ is contained in the smallest downset of $L$ containing $T$.
The \newword{canonical join representation} of $x$, if it exists, is the smallest antichain, in the sense of $\ll$, that is a join representation of~$x$.
It is well known that a finite lattice is join-semidistributive if and only if it has the property that every element has a canonical join representation.
(See, for example, \cite[Theorem~2.24]{FreeLattices} or \cite[Theorem~3-1.4]{AdarichevaNation}.)
Applying that fact to every lower interval $[\0,x]$, we see that a finitary meet-semilattice $L$ is join-semidistributive if and only if every element has a canonical join representation.

The following fact is stated as \cite[Proposition~9-5.30]{regions9} with the unnecessarily strong hypothesis of congruence uniformity (see Remark~\ref{more jis}).
But it is actually well known more generally with the hypothesis of join-semidistributivity, and the argument given here is essentially contained in the proof of \mbox{\cite[Theorem~3-1.4]{AdarichevaNation}}.
Given an edge $x\covered y$ in a finitary join-semidistributive meet-semilattice $L$, there is a unique smallest element $j_{x\covered y}$ of $\set{a\in L:a\le y,\,a\not\le x}$.
(The set $\set{a\in L:a\le y,\,a\not\le x}$ can be rewritten as $\set{a\in L:a\join x=y}$, which is finite because $L$ is finitary, so by join-semidistributivity the desired element $j_{x\covered y}$ is $\Meet\set{a\in L:a\le y,\,a\not\le x}$.)

\begin{proposition}\labelplus{semi cjr}
Suppose $L$ is a finitary join-semidistributive meet-semilattice and $y\in L$.
Then the canonical join representation of $y$ is $\set{j_{x\covered y}:x\covered y}$.
\end{proposition}
\begin{proof}
We first show that $y=\Join\set{j_{x\covered y}:x\covered y}$.
Certainly $y\ge j_{x\covered y}$ for all $x\covered y$.
If $y>\Join\set{j_{x\covered y}:x\covered y}$, then there exists $a$ with $\Join\set{j_{x\covered y}:x\covered y}\le a\covered y$.
But then $j_{a\covered y}\le a$, contradicting the definition of $j_{a\covered y}$.

We next show that $y=\Join\set{j_{x\covered y}:x\covered y}$ is the canonical join representation.
Suppose $y=\Join S$ for some antichain~$S$.
Every element of $S$ is less than or equal to~$y$.
For any $x\covered y$, there exists $s\in S$ with $s\ge j_{x\covered y}$.
(Otherwise, by the definition of $j_{x\covered y}$, every $s\in S$ has $s\le x$, contradicting the fact that $y=\Join S$.)
We see that, for all $x\covered y$, there exists an element of $S$ that is greater than or equal to $j_{x\covered y}$.
In other words, $\set{j_{x\covered y}:x\covered y}\ll S$.
\end{proof}

In light of Proposition~\ref{semi cjr}, the edges of a finitary join-semidistributive meet-semilattice $L$ are parametrized by pairs $(y,j)$ such that $y\in L$ and $j$ is a canonical joinand of $y$.
(We use the symbol $j$ here to emphasize the well known fact that a canonical joinand is always join-irreducible.)
The following theorem is stated in terms of this parametrization.

\begin{theorem}\labelplus{semi forcing}
Let $(y,j)$ and $(y',j')$ be edges in a finitary join-semidistributive meet-semilattice~$L$.
Then $(y,j)$ meet-forces $(y',j')$ if and only if $y'\le y$ and $j'\ge j$.
\end{theorem}
\begin{proof}
Let $x$ be such that $j=j_{x\covered y}$ and similarly let $x'$ be such that $j'=j_{x'\covered y'}$.
Lemma~\ref{conab lemma} says that $(y,j)$ meet-forces $(y',j')$ if and only if $y'\le y$ and $y'\meet x\le x'$.
We prove, given $y'\le y$, that $y'\meet x\le x'$ if and only if $j'\ge j$.

Suppose $j'\ge j$.
Therefore, $y'\not\le x$, because otherwise $j\le j'\le y'\le x$, which contradicts the definition of~$j=j_{x\covered y}$.
If $y'\meet x\not\le x'$, then by the definition of $j'=j_{x'\covered y'}$, we have $y'\meet x\ge j'\ge j$, contradicting the fact that $j=j_{x\covered y}\not\le x$.
By this contradiction, we see that $y'\meet x\le x'$.

Conversely, suppose $y'\meet x\le x'$.
In other words, every element below both $y'$ and $x$ is also below $x'$.
By definition, $j'=j_{x'\covered y'}$ is below $y'$ but not below $x'$ and therefore $j'$ is not below $x$.
But also $j'\le y'\le y$.
Since $j$ is the smallest element below $y$ but not below $x$, we conclude that $j'\ge j$.
\end{proof}

\subsection{Meet-congruences of finitary lower-polygonal meet-semilattices}\label{lower poly sec}
A \newword{polygon} in a partially ordered set is an interval $[x, y]$ that is the union of two finite maximal chains from $x$ to $y$, with these chains having at least three elements each and being disjoint except at $x$ and $y$.
When we refer to the two \newword{chains} of a polygon, we mean these two maximal chains from~$x$ to~$y$.
A finitary meet-semilattice is \newword{lower-polygonal} if whenever an element~$y$ covers distinct elements $x_1$ and $x_2$, the interval $[x_1\meet x_2,y]$ is a polygon.
In this section, we characterize the meet-congruences on finitary lower-polygonal meet-semilattices in terms of the sets of edges that they contract.

Given a polygon $[x,y]$, the two edges incident to $y$ are called the \newword{top edges}, the two edges incident to $x$ are called \newword{bottom edges}, and the rest of the edges in the interval are called \newword{side edges}.
Two edges in the polygon are \newword{opposite} if they are not in the same chain.

\begin{lemma}\label{meet-forcing polygons}
Suppose $L$ is a polygon.
Then each top edge of $L$ meet-forces all opposite side edges (if there are any) and the opposite bottom edge.
These are the only non-reflexive meet-forcing relations in $L$.
\end{lemma}
\begin{proof}
Suppose the two top edges of $L$ are $p\covered y$ and $q\covered y$ and suppose some meet-congruence $\Theta$ on $L$ has $p\equiv_\Theta y$.
Then $x=q\meet p\equiv_\Theta q\meet y=q$.
Thus the top edge $p\covered y$ meet-forces all the edges in the chain from $x$ to $q$.
These are the opposite side edges and the opposite bottom edge.
The equivalence relation whose nontrivial classes are $[p,y]$ and $[x,q]$ is easily seen, using Proposition~\ref{meet cong order}, to be a meet-congruence, so the top edge meet-forces no additional edges.

Lemma~\ref{meet_cong_order_ideals} shows that the equivalence relation that contracts a bottom edge and no other edges is a meet-congruence.
Again using Proposition~\ref{meet cong order}, we can easy check that the equivalence relation that contracts a side edge and no other edges is a meet-congruence.
Thus there are no other non-reflexive meet-forcing relations.
\end{proof}

Suppose $L$ is a finitary lower-polygonal meet-semilattice.
We will give a version of Proposition~\ref{vague characterization} that is ``local'' in the sense of polygons.
In accordance with Lemma~\ref{meet-forcing polygons}, we define a relation on the set of edges of $L$ called \newword{meet-forcing in polygons}:
Given edges $a\covered b$ and $c\covered d$, we say that \newword{$a\covered b$ meet-forces $c\covered d$ in a polygon} if there exists a polygon in $L$ such that $a\covered b$ is a top edge and $c\covered d$ is an opposite side edge or is the opposite bottom edge. 

Recall from Section~\ref{ji mc sec} the definition of a transitively closed set of edges of~$L$.
A weaker condition on a set $\E$ of edges is that it is \newword{transitively closed in polygons}, meaning that for any polygon in $L$, the restriction of $\E$ to the polygon is transitively closed.
More directly, $\E$ \emph{fails} to be transitively closed in polygons if and only if there is a polygon in $L$ such that $\E$ contains all but one of the edges of the polygon.

\begin{theorem}\labelplus{mc and lp forcing}
Suppose $L$ is a finitary lower-polygonal meet-semilattice and~$\E$ is a set of edges of $L$.
There exists a meet-congruence $\Theta$ with $\edges(\Theta)=\E$ if and only if $\E$ is closed under meet-forcing in polygons and transitively closed in polygons.
\end{theorem}

The key observation behind the proof of Theorem~\ref{mc and lp forcing} is that if $\E$ is closed under meet-forcing in polygons and transitively closed in polygons and if $\E$ contains all the edges on one chain of some polygon, then it contains all the edges on the other chain.  
The observation enters the proof through the following lemmas.

\begin{lemma}\label{mclp force lemma 1}
Suppose $L$ is a finitary lower-polygonal meet-semilattice and $\E$ is a set of edges of $L$ that is closed under meet-forcing in polygons and transitively closed in polygons.
Suppose $x\covered y$ and there is a sequence ${x\ge y_0,y_1,\ldots,y_k=y}$ such that for all $i=1,\ldots,k$, the pair $\set{y_{i-1},y_i}$ is an edge in~$\E$, either $y_{i-1}\covered y_i$ or $y_{i-1}\covers y_i$.
Then $x\covered y$ is in~$\E$.
\end{lemma}
\begin{proof}
We argue by induction on $y$ in the lattice $L$.
Since $y$ is finitary, the induction eventually reaches the point where $\0\covered y$, and we will see below that the lemma is true in that case.

We can assume that $x\ge y_0\covers y_1\covers\cdots\covers y_i\covered\cdots\covered y_{k-1}\covered y_k=y$ for some ${i\in\set{0,1,\ldots,k}}$.
If not, then there exists $i\in\set{1,\ldots,k-1}$ with $y_{i-1}\covered y_i\covers y_{i+1}$.
If $y_{i-1}=y_{i+1}$, then we can delete $y_i$ from the sequence.
Otherwise, $[y_{i-1}\meet y_{i+1},y_i]$ is a polygon.
Because $\E$ is closed under meet-forcing in polygons, we can replace the sequence $y_{i-1},y_i,y_{i+1}$ with the other sequence from $y_{i-1}$ to $y_{i+1}$ in the polygon (going downwards through $y_{i-1}\meet y_{i+1}$ rather than upwards through $y_i$).
The result is a new sequence of edges in $\E$ connecting $x$ to $y$. 
Making such deletions or replacements repeatedly, since $L$ is finitary, we eventually obtain a sequence with the desired property.
If $i>0$, we can delete initial entries of the sequence, so we may as well assume that $x\ge y_0\covered y_1\covered\cdots\covered y_k=y$.

If $y_{k-1}=x$, then we are done.
(If $\0\covered y$, then $k=1$ and $y_{k-1}=y_0=x$, and this is the base case of the induction.)
If not, then $[x\meet y_{k-1},y]$ is a polygon.
There exists $i$ with $0\le i\le k-1$ and a (possibly empty) sequence $a_0,\ldots,a_\ell$ of elements such that one of the chains of the polygon is
\[x\meet y_{k-1}=a_0\covered a_1\covered\cdots\covered a_\ell\covered y_i\covered y_{i+1}\covered \cdots\covered y_k=y.\]

Since $y_0\le x$ and $y_0\le y_{k-1}$, also $y_0\le x\meet y_{k-1}=a_0\covered a_1\covered\cdots\covered a_\ell$.
Since there is a sequence $a_\ell\ge y_0\covered y_1\covered\cdots\covered y_i$ of edges in~$\E$ and because $y_i<y$, by induction, the edge $a_\ell\covered y_i$ is in~$\E$.
Then there is a sequence $a_{\ell-1}\ge y_0\covered y_1\covered\cdots\covered y_i\covers a_\ell$ of edges in $\E$, so by induction, the edge $a_{\ell-1}\covered a_\ell$ is in~$\E$.
Continuing in this manner, we see that one entire chain of the polygon consists of edges in~$\E$.
The key observation, mentioned before the statement of the lemma, is that, in this case, because $\E$ is closed under meet-forcing in polygons and transitively closed in polygons, every edge on the other chain of the polygon is also in~$\E$.
In particular, $x\covered y$ is in $\E$.
\end{proof}

\begin{lemma}\label{mclp force lemma 2}
Suppose $L$ is a finitary lower-polygonal meet-semilattice and $\E$ is a set of edges of $L$ that is closed under meet-forcing in polygons and transitively closed in polygons.
If $a\covered b$ is in $\E$ and $d<b$, then every edge in the interval $[a\meet d,d]$ is in $\E$.
\end{lemma}
\begin{proof}
If $d\le a$, then $d\meet a=d$ and the lemma is true vacuously.
We argue by induction on $b$ in the lattice $L$.
The base case is where the interval $[\0,b]$ is a chain, so that $d\le a$.
For the rest of the proof, assume $d\not\le a$.

Let $e$ be an element of $L$ with $d\le e\covered b$.  
Since $d\not\le a$, also $e\neq a$, so there is a polygon $[a\meet e,b]$.
Name some of the elements of one chain of this polygon as $a\meet e=f_0\covered f_1\covered\cdots\covered f_\ell\le e\covered b$ such that $f_\ell$ is the smallest element on that chain with $f_\ell\ge d$.
Since~$\E$ is closed under meet-forcing in polygons, $f_{i-1}\covered f_i$ is in $\E$ for all $i=1,\ldots,\ell$.
If $f_\ell=d$, then $a\meet d=a\meet e$ so the interval $[a\meet d,d]$ is the chain $f_0\covered f_1\covered\cdots\covered f_\ell$, consisting of edges in $\E$, and we are done.
Thus assume $d<f_\ell$.

Define $g_i=f_i\meet d$ for $i=0,\ldots,\ell$, so that $g_0=(a\meet e)\meet d=a\meet(e\meet d)=a\meet d$ and $g_\ell=d$.
Since $d<f_\ell$ and $[a\meet e,b]$ is a polygon, also $d\not\ge f_i$ (and thus $g_i<f_i$) for $i=1,\ldots,\ell$.
For each $i=1,\ldots,\ell$, we can apply the lemma by induction, because $f_{i-1}\covered f_i$ is in $\E$ and $g_i<f_i$.
Thus for all $i=1,\ldots,\ell$, every edge in the interval $[g_{i-1},g_i]$ is in $\E$.

In particular, there is a chain from $g_0=a\meet d$ to $g_\ell=d$ consisting of edges in $\E$.
If some edge in $[a\meet d,d]$ is not in $\E$, choose an edge $x\covered y$ to maximize $y$ among edges in $[a\meet d,d]$ that are not in $\E$.
Therefore, there is a chain from $y$ to $d$ consisting of edges in $\E$.
Concatenating that chain with the reverse of a chain from $a\meet d$ to~$d$ consisting of edges in $\E$, we obtain a sequence of edges in $\E$ starting at $y$ and ending below $x$.
Thus Lemma~\ref{mclp force lemma 1} says that $x\covered y$ is in~$\E$.
By this contradiction, we see that every chain in $[a\meet d,d]$ is in~$\E$.
\end{proof}

\begin{proof}[Proof of Theorem~\ref{mc and lp forcing}]  
Suppose $\Theta\in\meetCon(L)$.
Because $\Theta$ is an equivalence relation, $\edges(\Theta)$ is transitively closed in polygons.
Since the restriction of $\Theta$ to any polygon is a meet-congruence on the polygon, it is immediate from Lemma~\ref{meet-forcing polygons} that $\edges(\Theta)$ is closed under meet-forcing in polygons.

Conversely, suppose $\E$ is a set of edges of $L$ that is closed under meet-forcing in polygons and transitively closed in polygons.
Let $x\covered y$ be an edge in $L$ and suppose there is a sequence ${x=x_0,x_1,\ldots,x_k=y}$ such that for all $i=1,\ldots,k$, either $x_{i-1}\covered x_i$ or $x_{i-1}\covers x_i$ is an edge in~$\E$.
Then $x\covered y$ is in~$\E$ by Lemma~\ref{mclp force lemma 1}, so $\E$ is transitively closed.
Suppose $a\covered b$ is an edge in $\E$ that meet-forces a different edge $c\covered d$.
Lemma~\ref{conab lemma} says that $d<b$ and $d\meet a\le c$.
Thus Lemma~\ref{mclp force lemma 2} says that every edge in the interval $[d\meet a,d]$ is in $\E$, so in particular $c\covered d$ is in~$\E$.
We see that $\E$ is closed under meet-forcing.
Now Proposition~\ref{vague characterization} says that there exists a meet-congruence $\Theta$ with $\edges(\Theta)=\E$.
\end{proof}

\begin{remark}\label{really surprised this isn't true}
Familiarity with the theory of lattice congruences on polygonal lattices may lead one to attempt to prove the following \emph{incorrect statement}:
``Suppose~$L$ is a finitary lower-polygonal meet-semilattice.  
A set $\E$ of edges of $L$ is closed under meet-forcing if and only if it is closed under meet-forcing in polygons.''
The left picture of Figure~\ref{surprised} shows a finite lower-polygonal lattice that admits a counterexample.
\begin{figure}
    \includegraphics{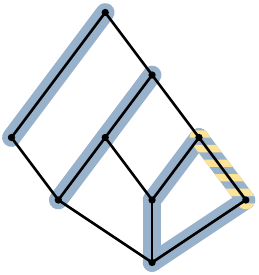}
    \qquad\qquad
    \includegraphics{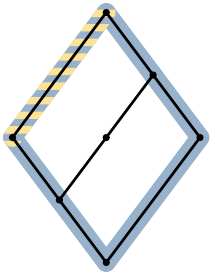}
    \caption{Counterexamples to some incorrect statements}
    \label{surprised}
\end{figure}
The solid-shaded set of edges is closed under meet-forcing in polygons but not closed under meet-forcing.
The striped-shaded edge is meet-forced by the top-left shaded edge in the diagram.  

Similarly, one might be attempt to prove another \emph{incorrect statement}: 
``Suppose~$L$ is a finitary lower-polygonal meet-semilattice.  
A set $\E$ of edges of $L$ is transitively closed if and only if it is transitively closed in polygons.''
The right picture shows a finite lower-polygonal lattice and a set of shaded edges that is transitively closed in polygons but not transitively closed.

The key observation, made in the paragraph after the statement of Theorem~\ref{mc and lp forcing}, underlies the whole proof of the theorem.
The observation uses meet-forcing in polygons and transitivity in polygons at the same time in the same polygon.
These two counterexamples highlight the fact that meet-forcing in polygons and transitivity in polygons are separately not nearly as strong.
\end{remark}

Theorem~\ref{mc and lp forcing} combines with Theorem~\ref{mi mc thm}.\ref{max not contracting edges} to prove a characterization, in the lower-polygonal case, of meet-congruences in terms of sets of edges they contract (or more correctly, sets of edges they don't contract).
To state this characterization, we define a ``reversed'' notion of meet-forcing in polygons.

Suppose $L$ is a finitary, lower-polygonal meet-semilattice.
Given edges $a\covered b$ and $c\covered d$, we say that \newword{$c\covered d$ meet-contraforces $a\covered b$ in a polygon} if there exists a polygon in $L$ having $c\covered d$ as a bottom or side edge and having $a\covered b$ as the opposite top edge. 
Thus $c\covered d$ meet-contraforces $a\covered b$ in a polygon if and only if $a\covered b$ meet-forces $c\covered d$ in a polygon.
The ``contra'' in the term suggests ``contrapositive''. 

Given a meet-congruence $\Theta$, write $\nonedges(\Theta)$ for the complement of $\edges(\Theta)$, or in other words the set of edges of $L$ \emph{not} contracted by~$\Theta$.

\begin{theorem}\labelplus{contra}
Suppose $L$ is a finitary lower-polygonal meet-semilattice and $\Theta$~is a meet-con\-gru\-ence on $L$.
Then $\nonedges(\Theta)$ is the smallest set of edges that is closed under meet-contraforcing in polygons and contains all edges $a\covered b$ such that $b\in\JIrr(\pdt(L))$.
\end{theorem}

The proof of Theorem~\ref{contra} uses the following lemma.

\begin{lemma}\label{meet force poly 1}
Suppose $L$ is a finitary lower-polygonal meet-semilattice and $\E$ is a set of edges that is closed under meet-forcing in polygons.
Suppose there is a chain ${z_0\covered z_1\covered\cdots\covered z_k}$ consisting of edges in $\E$ and having $y\le z_k$.
Then there exists a chain ${y\meet z_0=y_0\covered y_1\covered\cdots\covered y_\ell=y}$ consisting of edges in $\E$.
\end{lemma}
\begin{proof}
We argue by induction on~$z_k$. 
The base case is where $z_k$ covers $\0$, so that $k\in\set{0,1}$, $x=\0$ and $y=z_k$.
If $y=z_k$, then the desired chain is ${z_0\covered z_1\covered\cdots\covered z_k}$.
Otherwise, since $L$ is finitary, there exists $a\in L$ with $y\le a\covered z_k$.
If $a=z_{k-1}$, then the desired chain is ${z_0\covered z_1\covered\cdots\covered z_{k-1}}$.
If not, there is a polygon $P=[a\meet z_{k-1},z_k]$.
Because $z_{k-1}\covered z_k$ is in $\E$ and $\E$ is closed under meet-forcing in polygons, the chain in $P$ from $a\meet z_{k-1}$ up to $a$ consists of edges in~$\E$.
By induction, since $a\meet z_{k-1}\le z_{k-1}$ and using the chain ${z_0\covered z_1\covered\cdots\covered z_{k-1}}$, there is a chain from $(a\meet z_{k-1})\meet z_0=a\meet z_0$ up to $a\meet z_{k-1}$ consisting of edges in~$\E$.
Concatenating, we obtain a chain of edges in $\E$ from $(a\meet z_0)$ up to~$a$.
Since $y\le a$, by induction, there is a chain ${y\meet z_0=y_0\covered y_1\covered\cdots\covered y_\ell=y}$ consisting of edges in~$\E$.
\end{proof}

\begin{proof}[Proof of Theorem~\ref{contra}]
Let $\E^c$ denote the smallest set of edges that contains all edges $(a\covered b)$ such that $b\in\JIrr(\pdt(L))$ and is closed under meet-contraforcing in polygons.
Let $\E$ be the complement of $\E^c$ in the set of all edges of $L$.
Then~$\E$ is closed under meet-forcing in polygons, because $\E^c$ is closed under meet-contraforcing in polygons. 

We claim that for any edge $a\covered b$ in $\E^c$, there is no chain ${b_0\covered b_1\covered\cdots\covered b_k=b}$ consisting of edges in $\E$ and having $a\ge b_0$.
Supposing to the contrary, since~$L$ is finitary, we can choose $a\covered b$ to minimize $b$ among edges in $\E^c$ admitting such a chain.
The edge $b_{k-1}\covered b$ is in $\E$ and so is distinct from $a\covered b$.
Thus the definition of $\E^c$ implies that there is some edge $c\covered d$ in $\E^c$ that meet-contraforces $a\covered b$ in a polygon $P$.
In particular $d<b_k=b$, so Lemma~\ref{meet force poly 1} says that there exists a chain ${d\meet b_0=d_0\covered d_1\covered\cdots\covered d_\ell=d}$ consisting of edges in $\E$.
But $b_0\le a$ and $a$ and $d$ are on opposite sides of $P$, so $d\meet b_0$ is less than or equal to the bottom element of~$P$, and thus $c\ge d\meet b_0$.
Since $c\ge d\meet b_0$ and $d<b$, this is a contradiction to the minimality of $a\covered b$, and that proves the claim.

If $\E$ fails to be transitively closed in polygons, then since $\E$ is closed under meet-forcing, there is a polygon $P$ with all its edges in $\E$ except for a top edge $a\covered b$ of~$P$.
But taking the chain of $P$ not containing $a$, we contradict the claim.
Thus $\E$ is transitively closed in polygons.

Since $\E$ is closed under meet-forcing in polygons and transitively closed in polygons, Theorem~\ref{mc and lp forcing} says that there exists a meet-congruence $\Psi$ with $\edges(\Psi)=\E$.
Theorem~\ref{mi mc thm}.\ref{max not contracting edges} says that $\Theta$ is the unique largest meet-congruence that does not contract any edges $(a\covered b)$ such that $b\in\JIrr(\pdt(L))$, so $\Psi\le\Theta$.
If $\Psi<\Theta$, then there is an edge $x\covered y$ in $\edges(\Theta)\cap\E^c$.
There is a sequence of meet-forcings in polygons that shows (by Lemma~\ref{meet-forcing polygons}) that $x\covered y$ meet-forces an edge $a\covered b$ with $b\in\JIrr(\pdt(L))$.
But this is a contradiction, because then $\pdt(b)\le a<b$.
Therefore $\Psi=\Theta$, so $\nonedges(\Theta)=\E^c$ as desired.
\end{proof}

\begin{remark}\labelplus{make them}
Theorems~\ref{mc and lp forcing} and~\ref{contra} provide two ways to generate examples of meet-congruences on a given lower-polygonal finitary meet-semilattice~$L$.
Theorem~\ref{mc and lp forcing} suggests choosing some edges of $L$ to contract and then adding edges as required, to make a set $\E$ of edges that is closed under meet-forcing in polygons and transitively closed in polygons.
There is a meet-congruence $\Theta$ with $\edges(\Theta)=\E$.
Since $L$ is finitary, if the initial set of chosen edges is finite, then $\E$ is finite.

On the other hand, Theorem~\ref{contra} suggests choosing some set $S$ of elements of~$L$ to be in $\pdt(L)$, constructing the set of all edges whose tops are in~$S$, 
and adding edges to get a set $\E^c$ that is closed under meet-contraforcing in polygons.
Then there is a meet-congruence $\Theta$ with $\nonedges(\Theta)=\E^c$ and furthermore ${\JIrr(\pdt(L))\subseteq S\subseteq\pdt(L)}$.
Any elements of $S$ that are not in $\JIrr(\pdt(L))$ are redundant, in the sense that those elements are obtained from elements of $S\cap\JIrr(\pdt(L))$ by iterations of meet-contraforcing in polygons.
If $S$ is finite, then the initial set of edges is also finite, but $\nonedges(\Theta)$ may still be infinite.
\end{remark}

We now give a condition on a meet-congruence $\Theta$, in the lower-polygonal case, that strengthens Proposition~\ref{quot covers} and implies the conditions of Theorem~\ref{ji sets coincide}.  
Suppose $L$ is a finitary lower-polygonal meet-semilattice and $\Theta$ is a meet-congruence on~$L$.
We say that $\Theta$ \newword{respects lower polygons} if, for all polygons~$P$, whenever~$\Theta$ contracts all side edges and the bottom edge in one chain of $P$, it also contracts the top edge in the other chain of~$P$.

\begin{proposition}\labelplus{rp covers}
Suppose $L$ is a finitary lower-polygonal meet-semilattice and suppose~$\Theta$ is a meet-congruence on~$L$ that respects lower polygons.
For each $x\in \pdt(L)$, the map~$\pdt$ restricts to a bijection between the elements of $L$ covered by $x$ in $L$ and the elements of $\pdt(L)$ covered by $x$ in $\pdt(L)$.
\end{proposition}
\begin{proof}
In light of Proposition~\ref{quot covers}, we must check that the set ${\sett{\pdt(z):z\covered x}}$ is an antichain.
Suppose for the sake of contradiction that for some $x\in \pdt(L)$ there exist $z_1\covered x$ and $z_2\covered x$ in $L$ with $z_1\neq z_2$, but $\pdt(z_1)\le\pdt(z_2)$.
Since $L$ is lower-polygonal, $[z_1\meet z_2,x]$ is a polygon.
Since $\pdt(z_1)\le z_1$ and $\pdt(z_1)\le\pdt(z_2)\le z_2$, also  $\pdt(z_1)\le z_1\meet z_2$.
Because the $\Theta$-class of $z_1$ is order-convex, the entire chain of covers from $z_1$ down to $z_1\meet z_2$ is contracted.
But $\Theta$ respects polygons, so the edge $z_2\covered x$ is contracted, contradicting the fact that $x\in\pdt(L)$.
By this contradiction, we conclude that ${\sett{\pdt(z):z\covered x}}$ is an antichain.
\end{proof}

The following proposition is an immediate consequence of Proposition~\ref{rp covers}.

\begin{proposition}\labelplus{poly jipdt}
Suppose $L$ is a finitary lower-polygonal meet-semilattice and suppose~$\Theta$ is a meet-congruence on~$L$ that respects lower polygons.
Then $\Theta$ satisfies the equivalent conditions of Theorem~\ref{ji sets coincide}.
\end{proposition}

\begin{remark} \labelplus{meet-quotients of lower-polygonal}
Lattice quotients of polygonal lattices are polygonal \cite[Proposition~9-6.9]{regions9}.
However, meet-quotients of lower-polygonal lattices are not necessarily lower-polygonal.
For example, consider the boolean lattice $L$ with three atoms.
If $x$ is one of the atoms, then there is a meet-congruence $\Theta$ whose only non-singleton class is $\set{\0,x}$.
The meet-quotient $\pdt(L)$ is not lower-polygonal because there exist coatoms $y$ and $z$ in $L$ whose meet is $x$ in~$L$ but whose meet is $\0$ in~$\pdt(L)$.
Thus, the interval $[y' \meet z', \1]$ is not a polygon in~$\pdt(L)$.
\end{remark}

\subsection{Meet-congruences of finitary upper-polygonal meet-semilattices}\label{upper poly sec}  
We continue the terminology surrounding polygons from Section~\ref{lower poly sec}.
To begin, we consider lattices rather than meet-semilattices.
A finitary lattice is \newword{upper-polygonal} if whenever an element~$x$ is covered by distinct elements $y_1$ and $y_2$, the interval $[x,y_1\join y_2]$ is a polygon.
It is \newword{polygonal} if it is both upper-polygonal and lower-polygonal.

\begin{proposition}\labelplus{u-p int}
Suppose $L$ is a finitary upper-polygonal lattice and $\Theta$ is a meet-congruence on~$L$.
The following are equivalent.
\begin{enumerate}[label=\rm(\roman*), ref=(\roman*)]
\item\label{u-p i 1}
Every $\Theta$-class is closed under the join operation.
\item\label{u-p i 2}
For every $\Theta$-class $C$ and polygon $P$, the intersection $C\cap P$ is an interval.
\item\label{u-p i 3}
If $\Theta$ contracts edges $x\covered y_1$ and $x\covered y_2$ with $y_1\neq y_2$, then $\Theta$ contracts all edges in the polygon $[x,y_1\join y_2]$.
\end{enumerate}
When $L$ is finite, condition~\ref{u-p i 1} is equivalent to the condition that every $\Theta$-class is an interval.
\end{proposition}

\begin{proof}
It is immediate that \ref{u-p i 1}$\implies$\ref{u-p i 2}$\implies$\ref{u-p i 3}.
Suppose \ref{u-p i 3} and suppose~$x$ and~$y$ are in some $\Theta$-class $C$.
By Proposition~\ref{meet cong order}, there is a path of edges of $L$, contained in~$C$, connecting $x$ to $y$.
By a construction similar (but dual) to a construction in Lemma~\ref{mclp force lemma 1}, we obtain a sequence $x=x_0\covered x_1\covered\cdots\covered x_i\covers\cdots\covers x_{k-1}\covers x_k=y$ in~$C$.  
(One uses \ref{u-p i 3} in place of closure under meet-forcing in polygons.)
We see that \ref{u-p i 1} holds.
The assertion about the finite case is true by Proposition~\ref{meet cong order}.
\end{proof}

One might define the notion of a finitary upper-polygonal meet-semilattice~$L$.
However, for $x$ and $y$ in $L$, a simplification of the proof of Proposition~\ref{u-p int} produces an upper bound for $x$ and $y$.
Thus $L$ is in fact a lattice.   
Instead, the appropriate generalization of the property of upper-polygonality to meet-semilattices is the following.
A finitary meet-semilattice is \newword{partial upper-polygonal} if whenever an element~$x$ is covered by distinct elements $y_1$ and $y_2$ and an upper bound for $y_1$ and~$y_2$ exists, the interval $[x,y_1\join y_2]$ is a polygon.

The property of partial upper-polygonality is particularly useful in testing \linebreak whether a subset is a partial join-sublattice, in the special case where the subset is a downset.
The following lemma is a ``BEZ-type lemma'' in the sense of \cite[Section~9-2.2]{regions9}.

\begin{lemma}\labelplus{partial u-p partial join}
Suppose $L$ is a finitary partial upper-polygonal meet-semilattice and $X$ is a downset in $L$.
Suppose that, whenever $x,y_1,y_2\in X$ have $x\covered y_1$ and $x\covered y_2$ and $y_1\join y_2$ exists, then $y_1\join y_2\in X$.
Then $X$ is a partial join-sublattice of~$L$.
\end{lemma}
\begin{proof}
Suppose $x$ and $y$ are elements of $X$ whose join exists in $L$.
We want to show that $x\join y\in X$.
Since $X$ is a downset, it is enough to show that $x$ and $y$ have an upper bound in~$X$.
There is a path $x=x_0,x_1,\ldots,x_k=y$ consisting of elements of $X$ that are below $x\join y$ with $x_{i-1}\covered x_i$ or $x_{i-1}\covers x_i$ for all $i=1,\ldots k$.
(For example, concatenate a path from $x$ down to $x\meet y$ with a path from $x\meet y$ up to~$y$.)
Suppose $x_{i-1}\covers x_i\covered x_{i+1}$ for some $i$.
If $x_{i-1}=x_{i+1}$, we can delete $x_i$ and $x_{i+1}$ to create a new path from $x$ to $y$.
If $x_{i-1}\neq x_{i+1}$, then since $x_{i-1}$ and $x_{i+1}$ have an upper bound $x\join y$, they have a join in~$L$.
Since~$L$ is partial upper-polygonal, $[x_i,x_{i-1}\join x_{i+1}]$ is a polygon.
By hypothesis, $x_{i-1}\join x_{i+1}\in X$, and since $X$ is a downset, the whole polygon is contained in $X$.
Thus we can replace $x_{i-1},x_i,x_{i+1}$ with the other sequence from $x_{i-1}$ to $x_{i+1}$ in the polygon (going upwards through $x_{i-1}\join x_{i+1}$ rather than downwards through~$x_i$).
Continuing in this manner, we modify the path until there exists no $i$ with $x_{i-1}\covers x_i\covered x_{i+1}$.
(The sequence of modifications terminates because at all steps the path is contained in the finite set $[\e,x\join y]$ and each modification only moves the path higher in that set.)
Reusing the symbols $x=x_0,x_1,\ldots,x_k=y$ for the modified path, we see that there exists~$i$ such that $x_i\ge x$ and $x_i\ge y$.
This is an upper bound for $x$ and $y$ in~$X$.
\end{proof}

\section{Join-congruences for combinatorialists}\label{joincomb sec}
In this section, we translate the results of Section~\ref{meetcomb sec} to the setting of join-semilattices, so that they can be easily applied to semilattices that appear ``in nature'' as join-semilattices.
Although it is true that all one must do is pass from~$L$ to the dual of $L$ and swap the words ``meet'' and ``join'', there is some syntactic subtlety:
We swap meets and joins in $L$ but we do not swap meets and joins in its meet-congruence lattice.
Thus, it seems prudent to provide the correct statements here to avoid errors in applying the results of Section~\ref{meetcomb sec} to join-semilattices.
For convenience in comparing results in this section with those in Section~\ref{meetcomb sec}, we have matched the numbering.

We fix $L$ to be a \newword{cofinitary join-semilattice}, meaning a nonempty partially ordered set such that every pair of elements has a join and, for every $x\in L$, the set $\set{y\in L:y\ge x}$ is finite.
We continue notation from Section~\ref{meetcomb sec} and allow some terminology (dual to terminology in Section~\ref{meetcomb sec}) to be defined implicitly by duality.
All of the results in this section are immediate dualizations of earlier results in the paper.

\setcounter{subsection}{1}

\setpropnumber{meet cong order}
\begin{proposition}\label{join cong order}
An equivalence relation $\Theta$ on a cofinitary join-semilattice $L$ is a join-congruence if and only if 
\begin{enumerate}[label=\rm(\roman*), ref=(\roman*)]
\item\label{join cong order 1}
Each $\Theta$-class is order-convex in $L$ and has a unique maximal element, and 
\item\label{join cong order 2}
The map $\pupt$ mapping each element to the maximal element of its $\Theta$-class is order-preserving.
\end{enumerate}
\end{proposition}

\setpropnumber{class cov}
\begin{proposition}\label{join class cov}
Suppose $L$ is a cofinitary join-semilattice and $\Theta$ is a join-con\-gru\-ence on $L$.
If $\Theta$-classes $C_1$ and $C_2$ have $C_1\covered C_2$ in $L/\Theta$, then there exist $x_1\in C_1$ and $x_2\in C_2$ such that $x_1\covered x_2$ in $L$.
More specifically, if $x_1$ is the maximal element of $C_1$, then there exists $x_2\in C_2$ such that $x_1\covered x_2$ in $L$.
\end{proposition}

\setpropnumber{quot pidown}
\begin{proposition}\label{quot piup}
Suppose $L$ is a cofinitary join-semilattice and $\Theta$ is a join-con\-gru\-ence on $L$.
The subposet $\pupt(L)$ is a join-semilattice, isomorphic to the quotient $L/\Theta$.
The map $\pupt$ is a surjective join-homomorphism from $L$ to $\pupt(L)$.
\end{proposition}

\setpropnumber{danger}
\begin{remark}\label{join danger}
The assertion, in Proposition~\ref{quot piup}, that $\pupt$ is a meet-homomorphism from $L$ to $\pupt(L)$ is 
\[\pupt(x\meet_L y)=\pupt(x)\meet_{\pupt}\pupt(y).\]
The less specific statement ``$\pupt(x\meet y)=\pupt(x)\meet\pupt(y)$'' invites erroneous proofs.
For additional (dual) details, see Remark~\ref{danger}.
\end{remark}

In light of Proposition~\ref{quot pidown}, we will often refer to $\pupt(L)$ as the quotient of $L$ modulo $\Theta$.
A \newword{partial meet-sublattice} of $L$ is a subset $S\subseteq L$ such that if $x,y\in S$ and $x\meet y$ exists in $L$, then $x\meet y\in S$.

\setpropnumber{quot partial}
\begin{proposition}\label{join quot partial}
Suppose $L$ is a cofinitary join-semilattice and $S\subseteq L$.
\begin{enumerate}[label=\bf\alph*., ref=\alph*]
\item \label{join qp1}
The following are equivalent.
\begin{enumerate}[label=\rm(\roman*), ref=(\roman*)]
\item There exists a join-congruence $\Theta$ such that $S=\pupt(L)$.
\item $S$ is a partial meet-sublattice of $L$ and contains~$\1$.
\item For all $x\in L$, the set $\set{a\in S:a\ge x}$ has a unique minimal element.
\end{enumerate}
\item \label{join qp2}
If $\Theta$ is a join-congruence with $S=\pupt(L)$, the map $\pupt$ sends an element $x\in L$ to the smallest element of $S$ above~$x$.
\item \label{join qp3}  
The map $\Theta\mapsto\pupt(L)$ is an anti-isomorphism from the set $\joinCon(L)$ of join-congruences on $L$, partially ordered by refinement, to the set of partial meet-sublattices of $L$ containing~$\1$, partially ordered by inclusion.
\end{enumerate}
\end{proposition}

\setpropnumber{quot is lat}
\begin{corollary}\labelplus{join quot is lat}
Suppose $L$ is a cofinitary lattice and $\Theta$ is a join-congruence of~$L$.
Then $\pupt(L)$ is a lattice.
\end{corollary}

\setpropnumber{quot full}
\begin{corollary}\label{join quot full}
If $L$ is a cofinitary lattice, then the map $\Theta\mapsto\pupt(L)$ is an anti-isomorphism from $\joinCon(L)$ to the set of meet-sublattices of $L$ containing~$\1$, partially ordered by inclusion.
\end{corollary}

\setpropnumber{quot covers}
\begin{proposition}\label{join quot covers}
Suppose $L$ is a cofinitary join-semilattice and $\Theta$ is a join-con\-gru\-ence on $L$.
For each $x$ in the quotient $\pupt(L)$, the set of elements covering~$x$ in $\pupt(L)$ is the set of minimal elements of the set $\{\pupt(a):a\covers_L x\}$.  
\end{proposition}

\setpropnumber{quot ji}
\begin{corollary}\label{quot mi}
Suppose $L$ is a cofinitary join-semilattice and $\Theta$ is a join-con\-gru\-ence on $L$.
An element $x\in\pupt(L)$ is meet-irreducible as an element of $\pupt(L)$ if and only if $x\neq\1$ and the set $\{\pupt(a):a\covers_L x\}$ has a unique minimal element.
\end{corollary}

\setcounter{subsection}{2}

\setpropnumber{meetCon sub}
\begin{proposition}\label{joinCon sub}
Suppose $L$ is a join-semilattice.
Then $\joinCon(L)$ is a complete lattice, and in fact a complete sublattice of the partition lattice of~$L$.
\end{proposition}

\setpropnumber{meetCon covers}
\begin{proposition}\label{joinCon covers}
Suppose $L$ is a cofinitary join-semilattice.
If $\Theta\covered\Psi$ in $\joinCon(L)$, then $\pupt(L)\setminus\piup_\Psi(L)$ has exactly one element.
\end{proposition}

\setpropnumber{graded}
\begin{corollary}\label{join graded}  
Suppose $L$ is a finite join-semilattice.
Then $\joinCon(L)$ is graded of rank $|L|-1$ with rank function $\rho(\Theta)=|L\setminus\pupt(L)|$.
\end{corollary}

\setcounter{subsection}{3}

A join-congruence $\Theta$ \newword{contracts} an edge $a\covered b$ if $a\equiv_\Theta b$.
We write $\JIconj ab$ for the unique smallest join-congruence contracting the edge $a\covered b$ and read this notation as ``the completely join-irreducible join-congruence specified by the edge $a\covered b$''.

\setpropnumber{ji mc thm}
\begin{theorem} \label{ji jc thm}
Suppose $L$ is a cofinitary join-semilattice.
\begin{enumerate}[label=\bf\alph*., ref=\alph*]
\item\label{join con bij}
The map sending an edge $a\covered b$ to the join-congruence $\JIconj ab$ is a bijection from the set of edges of $L$ to the set of completely join-irreducible join-congruences of~$L$.
\item\label{join join_smallest_meet_cong}
If $\Theta \in \joinCon(L)$, then $\Theta$ is the join of the join-congruences $\JIconj ab$ such that $a\covered b$ is an edge contracted by $\Theta$.
In symbols,
\[\Theta = \Join_{a \covered b, \ a \equiv_\Theta b} \JIconj ab.\]
\item\label{join max below}
The unique maximal join-congruence strictly below $\JIconj ab$ in $\joinCon(L)$ contracts every edge contracted by $\JIconj ab$ except the edge $a\covered b$.
\end{enumerate}
\end{theorem}

\setpropnumber{JIconm ab}
\begin{proposition}\label{JIconj ab}
Suppose $L$ is a cofinitary join-semilattice, let $a\covered b$ be an edge in $L$ and let $x\neq y\in L$.
Then $x\equiv y$ modulo $\JIconj ab$ if and only if $x,y\ge a$ and $b\join x=b\join y$.
More specifically, if $x<y$ then $x\equiv y$ modulo $\JIconj ab$ if and only if $x\ge a$ and $b\join x\ge y$.
\end{proposition}

\setpropnumber{JIconm quot}
\begin{corollary}\label{JIconj quot}
Suppose $L$ is a cofinitary join-semilattice and let $a\covered b$ be an edge in~$L$.
Then $\piup_{\JIconj ab}(L)=(L\setminus[a,\1])\cup[b,\1]$.
\end{corollary}

\setpropnumber{conab lemma}
\begin{lemma}\label{join conab lemma} 
Suppose $L$ is a cofinitary join-semilattice and suppose $a\covered b$ and $c\covered d$ are edges.
Then $\JIconj ab$ contracts $c\covered d$ if and only if $c\ge a$ and $b\join c\ge d$.
If so and if $c>a$, then there exists $e\neq b$ with $a\covered e\le c$.
\end{lemma}

\setpropnumber{meetCon atoms}
\begin{corollary}\label{joinCon atoms}
Suppose $L$ is a cofinitary join-semilattice and $\Theta$ is a join-con\-gru\-ence on $L$.
The following are equivalent.
\begin{enumerate}[label=\rm(\roman*), ref=(\roman*)]
\item\label{join atom}
$\Theta$ is an atom of $\joinCon(L)$, meaning that $\Theta$ covers the join-congruence whose classes are singletons.
\item\label{join one edge}
$\Theta$ contracts exactly one edge of $L$.
\item\label{join con ji}
$\Theta=\JIconj{m}{m^*}$ for some meet-irreducible element $m$ of $L$.
\end{enumerate}
\end{corollary}

Given $\Theta\in\joinCon(L)$, write $\edges(\Theta)$ for the set of edges contracted by~$\Theta$.
We say that an edge $a \covered b$ \newword{join-forces} an edge $c \covered d$ if every join-congruence contracting the edge $a \covered b$ also contracts the edge $c \covered d$.

\setpropnumber{vague characterization}
\begin{proposition}\label{join vague characterization} 
Suppose $L$ is a cofinitary join-semilattice and $\E$ is a subset of the set of edges of $L$.
There exists a join-congruence $\Theta$ with $\edges(\Theta)=\E$ if and only if $\E$ is closed under join-forcing and transitively closed.
\end{proposition}

\setpropnumber{meet and join of edges}
\begin{corollary}\label{join meet and join of edges}
Suppose $L$ is a cofinitary join-semilattice and $U$ is a nonempty set of join-congruences on~$L$.
\begin{enumerate}[label=\bf\alph*., ref=\alph*]
\item
The set of edges contracted by $\Meet U$ is $\bigcap_{\Theta\in U}\edges(\Theta)$.
\item
The set of edges contracted by $\Join U$ is the smallest transitively closed set of edges containing $\bigcup_{\Theta\in U}\edges(\Theta)$.
\end{enumerate}
\end{corollary}

Given $\Theta\in\joinCon(L)$, we say that $\Theta$ is \newword{generated} by a set of completely join-irreducible join-congruences when these join-congruences join to $\Theta$.
By extension, we say that $\Theta$ is \newword{generated} by contracting a certain set of edges.

\setcounter{subsection}{4}

In Theorem~\ref{mi jc thm}, below, the notation $\MIconj(x)$ stands for the unique largest join-congruence with the property that $x$ is the top element of its join-congruence class.
This notation should be read as ``the completely meet-irreducible join-congruence specified by $x$''.

\setpropnumber{mi mc thm}
\begin{theorem}\label{mi jc thm}
Suppose $L$ is a cofinitary join-semilattice.
\begin{enumerate}[label=\bf\alph*., ref=\alph*]
\item\label{join uncon}
If $x\in L\setminus\set{\1}$, the set $\sett{\Theta\in\joinCon(L):x=\pupt(x)}$ has a unique maximal element $\MIconj(x)$.
\item\label{join 2 classes}
Each join-congruence $\MIconj(x)$ has exactly two classes, $\set{z\in L:z\le x}$ and $\set{z\in L:z\not\le x}$.
\item\label{join mi mc bij}
The map sending $x$ to $\MIconj(x)$ is a bijection from $L\setminus\set{\1}$ to the set of completely meet-irreducible join-congruences of~$L$.
\item\label{join mi coatom}
A join-congruence is completely meet-irreducible in~$\joinCon(L)$ if and only if it is a coatom of~$\joinCon(L)$.
\item\label{join meet of mi}
If $\Theta\in\joinCon(L)$, then 
\[\Theta=\Meet_{x\in\pupt(L)\setminus\set{\1}}\MIconj(x).\]
\item\label{join better meet of mi}
If $\Theta\in\joinCon(L)$, then 
\[\Theta=\Meet_{x\in\MIrr(\pupt(L))}\MIconj(x).\]
\item\label{join minimal meet of mi}
If $\Theta\in\joinCon(L)$, then $\sett{\MIconj(x):x\in\MIrr(\pupt(L))}$ is the unique minimal set of completely meet-irreducible join-congruences whose meet is $\Theta$.  
\item\label{join max not contracting edges}  
If $\Theta\in\joinCon(L)$, then $\Theta$ is the unique largest join-congruence in $\joinCon(L)$ that does not contract any edges $(a\covered b)$ such that $a\in\MIrr(\pupt(L))$.
\end{enumerate}
\end{theorem}

In Assertions~\ref{join better meet of mi},~\ref{join minimal meet of mi}, and~\ref{join max not contracting edges} of Theorem~\ref{mi jc thm}, the set $\MIrr(\pupt(L))$ is the set of elements of $\pupt(L)$ that are meet-irreducible as elements of $\pupt(L)$, \emph{not} the set of meet-irreducible elements of $L$ that are in $\pupt(L)$.

\setpropnumber{ji sets coincide}
\begin{theorem}\label{mi sets coincide}
Suppose $L$ is a cofinitary join-semilattice and $\Theta$ is a join-con\-gru\-ence on $L$.
The following are equivalent.
\begin{enumerate}[label=\rm(\roman*), ref=(\roman*)]
\item\label{join 2 ji}
$\MIrr(\pupt(L))=\MIrr(L)\cap\pupt(L)$.
\item\label{join covers separate}
If $x\in\pupt(L)\setminus\set{\1}$ and $x$ is covered by more than one element in $L$, then the set $\sett{\pupt(a):a\covers_L x}$ has at least two distinct minimal elements.
\item\label{join JIrrL meet of mi}
The set $\sett{\MIconj(x):x\in\MIrr(L)\cap\pupt(L)}$ is the unique minimal set of completely meet-irreducible join-congruences whose meet is $\Theta$.  
\end{enumerate}
\end{theorem}

\setpropnumber{lattice nice meet}
\begin{corollary}\label{join lattice nice meet}
Suppose $L$ is a finite lattice and $\Theta$ is a lattice congruence on~$L$.
Then $\sett{\MIconj(x):x\in\MIrr(L)\cap\pupt(L)}$ is the unique minimal set of completely meet-irreducible join-congruences whose meet in $\joinCon(L)$ is $\Theta$.  
\end{corollary}

\setpropnumber{meet and join of uncontracted}
\begin{corollary}\label{meet and join of undistracted}
Suppose $L$ is a cofinitary join-semilattice and $U$ is a nonempty set of join-congruences on~$L$.
\begin{enumerate}[label=\bf\alph*., ref=\alph*]
\item\label{meet of undistracted}
$\piup_{\meet U}(L)$ is the smallest partial meet-sublattice of $L$ containing $\bigcup_{\Theta\in U}\pupt(L)$.
\item\label{join of undistracted}
$\piup_{\join U}(L)=\bigcap_{\Theta\in U}\pupt(L)$.
\end{enumerate}
\end{corollary}

\setpropnumber{special meet and join of uncontracted}
\begin{corollary}\label{join special meet and join of uncontracted}
Suppose $L$ is a cofinitary join-semilattice and $U$ is a nonempty set of join-congruences on~$L$ such that $\MIrr(\pupt(L))=\MIrr(L)\cap\pupt(L)$ for all $\Theta\in U$.
\begin{enumerate}[label=\bf\alph*., ref=\alph*]
\item\label{join special meet of uncontracted}
$\MIrr(\piup_{\Meet U}(L))=\MIrr(L)\cap\piup_{\Meet U}(L)$ and $\displaystyle\bigcup_{\Theta\in U}\sett{\MIconj(x):x\in\MIrr(\pupt(L))}$ is the unique minimal set of completely meet-irreducible join-congruences whose meet in $\joinCon(L)$ is $\Meet U$.
\item\label{join special join of uncontracted}
Suppose also that $\MIrr(\piup_{\Join U}(L))=\MIrr(L)\cap\piup_{\Join U}(L)$.
Then the intersection $\bigcap_{\Theta\in U}\sett{\MIconj(x):x\in\MIrr(\pdt(L))}$ is the unique minimal set of completely meet-irreducible join-congruences whose meet in $\joinCon(L)$ is~$\Join U$.
\end{enumerate}
\end{corollary}

\setpropnumber{lattice meet and join of uncontracted}
\begin{corollary}\label{join lattice meet and join of uncontracted}
Suppose $L$ is a finite lattice and $U$ is a nonempty set of lattice congruences on~$L$.
\begin{enumerate}[label=\bf\alph*., ref=\alph*]
\item\label{join lattice special meet of uncontracted}
$\bigcup_{\Theta\in U}\sett{\MIconj(x):x\in\MIrr(\pupt(L))}$ is the unique minimal set of completely meet-irreducible join-congruences whose meet in $\joinCon(L)$ is $\Meet U$.
\item\label{join lattice special join of uncontracted}
$\bigcap_{\Theta\in U}\sett{\MIconj(x):x\in\MIrr(\pupt(L))}$ is the unique minimal set of completely meet-irreducible join-congruences whose meet in $\joinCon(L)$ is $\Join U$.
\end{enumerate}
\end{corollary}

\setcounter{subsection}{5}

A join-semilattice $L$ is \newword{join-semidistributive} if and only
if it satisfies the following condition for any elements $x,y,z\in L$:
If $x\join y=x\join z$ and $y\meet z$ exists, then also $x\join(y\meet
z)=x\join y$.
It is \newword{meet-semidistributive} if and only if it satisfies the
following condition for any elements $x,y,z\in L$:
If $x\meet y$ and $x\meet z$ exist and are equal, then $x\meet(y\join
z)$ also exists and equals $x\meet y$.
It is \newword{semidistributive} if it is both join-semidistributive
and meet-semidistributive.

\setpropnumber{m-sd JIcon}
\begin{proposition}\label{join m-sd JIcon}
Suppose $L$ is a cofinitary join-semidistributive join-semilattice and $a\covered b$ in $L$.
Every join-congruence class of the completely join-irreducible join-congruence $\JIconj ab$ is an interval.
\end{proposition}

We remark that the conclusion of Proposition~\ref{join m-sd JIcon} does not hold for arbitrary join-congruences of~$L$.

A \newword{meet representation} of an element $x$ in a join-semilattice $L$ is a valid expression $x=\Meet S$.
The \newword{canonical meet representation} of $x$, if it exists, is the highest antichain $S$ such that $x=\Meet S$.
Here ``highest'' means that if $T$ is an antichain with $x=\Meet T$, then the smallest upset of $L$ containing $S$ is contained in the smallest upset of $L$ containing $T$.
A cofinitary join-semilattice $L$ is meet-semidistributive if and only if every element of $L$ has a canonical meet representation.

Given an edge $x\covered y$ in a cofinitary meet-semidistributive join-semilattice $L$, there is a unique largest element $m_{x\covered y}$ of $\set{a\in L:a\ge x,\,a\not\ge y}$.

\setpropnumber{semi cjr}
\begin{proposition}\label{semi cmr}
Suppose $L$ is a cofinitary meet-semidistributive join-semilattice and $x\in L$.
Then the canonical meet representation of $x$ is $\set{m_{x\covered y}:x\covered y}$.
\end{proposition}

Proposition~\ref{semi cmr} allows us to parametrize the edges of a cofinitary meet-semi\-distributive join-semilattice $L$ by pairs $(x,m)$ such that $x\in L$ and $m$ is a canonical meetand of $x$.
The use of the symbol $m$ here emphasizes the well known fact that a canonical meetand is always meet-irreducible.

\setpropnumber{semi forcing}
\begin{theorem}\labelplus{join semi forcing}
Let $(x,m)$ and $(x',m')$ be edges in a cofinitary meet-semi\-distrib\-utive join-semilattice~$L$.
Then $(x,m)$ join-forces $(x',m')$ if and only if $x'\ge x$ and $m'\le m$.
\end{theorem}

\setcounter{subsection}{6}

A cofinitary join-semilattice $L$ is \newword{upper-polygonal} if whenever an element~$x$ is covered by distinct elements $y_1$ and $y_2$, the interval $[x,y_1\join y_2]$ is a polygon.
Suppose~$L$ is a cofinitary upper-polygonal join-semilattice.
We define \newword{join-forcing in polygons}:
Given edges $a\covered b$ and $c\covered d$, we say that \newword{$a\covered b$ join-forces $c\covered d$ in a polygon} if there exists a polygon in $L$ such that $a\covered b$ is a bottom edge and $c\covered d$ is an opposite side edge or is the opposite top edge.
Recall from Section~\ref{lower poly sec} the definition of a set of edges that is transitively closed in polygons.

\setpropnumber{mc and lp forcing}
\begin{theorem}\label{jc and up forcing}
Suppose $L$ is a cofinitary upper-polygonal join-semilattice and $\E$ is a set of edges of $L$.
There exists a join-congruence $\Theta$ with $\edges(\Theta)=\E$ if and only if $\E$ is closed under join-forcing in polygons and transitively closed in polygons.
\end{theorem}

We say that \newword{$c\covered d$ join-contraforces $a\covered b$ in a polygon} if there exists a polygon in $L$ having $c\covered d$ as a top or side edge and having $a\covered b$ as the opposite bottom edge. 
Given join-congruence $\Theta$, write $\nonedges(\Theta)$ for the set of edges of $L$ \emph{not} contracted by~$\Theta$.

\setpropnumber{contra}
\begin{theorem}\label{join contra}
Suppose $L$ is a cofinitary upper-polygonal join-semilattice and $\Theta$ is a join-con\-gru\-ence on $L$.
Then $\nonedges(\Theta)$ is the smallest set of edges that is closed under join-contraforcing in polygons and contains all edges $a\covered b$ such that $a\in\MIrr(\pupt(L))$.
\end{theorem}

\setpropnumber{make them}
\begin{remark}\label{join make them}
Theorem~\ref{jc and up forcing} suggests a way to make specific examples of join-congruences for fixed $L$:
Choose some edges of $L$ to contract and then add edges that are required to make a set $\E$ of edges that is closed under join-forcing in polygons and transitively closed in polygons.
Then there is a join-congruence $\Theta$ with $\edges(\Theta)=\E$.
Theorem~\ref{join contra} suggests another way:
Choosing $S\subseteq L$, construct the set of all edges whose bottoms are in~$S$, and add edges to get a set $\E^c$ that is closed under join-contraforcing in polygons.
This determines a meet-congruence~$\Theta$ with $\nonedges(\Theta)=\E^c$ and $\MIrr(\pupt(L))\subseteq S\subseteq\pupt(L)$.
\end{remark}

If $L$ is a cofinitary upper-polygonal join-semilattice, a join-congruence $\Theta$ on~$L$ \newword{respects upper polygons} if, for all polygons~$P$, whenever $\Theta$ contracts all side edges and the top edge in one chain of $P$, it also contracts the bottom edge in the other chain of~$P$.

\setpropnumber{rp covers}
\begin{proposition}\label{rp covered}
Suppose $L$ is a cofinitary upper-polygonal join-semilattice and suppose~$\Theta$ is a join-congruence on~$L$ that respects upper polygons.
For each $x\in \pupt(L)$, the map~$\pupt$ restricts to a bijection between the elements of $L$ that cover $x$ in $L$ and the elements of $\pupt(L)$ that cover $x$ in $\pupt(L)$.
\end{proposition}

\setpropnumber{poly jipdt}
\begin{proposition}\labelplus{poly jipupt}
Suppose $L$ is a cofinitary upper-polygonal join-semilattice and suppose~$\Theta$ is a join-congruence on~$L$ that respects upper polygons.
Then $\Theta$ satisfies the equivalent conditions of Theorem~\ref{mi sets coincide}.
\end{proposition}

\setcounter{subsection}{7}

A cofinitary lattice is \newword{lower-polygonal} if whenever an element~$y$ covers distinct elements $x_1$ and $x_2$, the interval $[x_1\meet x_2,y]$ is a polygon.

\setpropnumber{u-p int}
\begin{proposition}\label{l-p int}
Suppose $L$ is a cofinitary lower-polygonal lattice and $\Theta$ is a join-congruence on~$L$.
The following are equivalent.
\begin{enumerate}[label=\rm(\roman*), ref=(\roman*)]
\item\label{l-p i 1}
Every $\Theta$-class is closed under the meet operation.
\item\label{l-p i 2}
For every $\Theta$-class $C$ and polygon $P$, the intersection $C\cap P$ is an interval.
\item\label{l-p i 3}
If $\Theta$ contracts edges $x_1\covered y$ and $x_2\covered y$ with $x_1\neq x_2$, then $\Theta$ contracts all edges in the polygon $[x_1\meet x_2,y]$.
\end{enumerate}
When $L$ is finite, condition~\ref{l-p i 1} is equivalent to the condition that every $\Theta$-class is an interval.
\end{proposition}

A cofinitary join-semilattice is \newword{partial lower-polygonal} if whenever an element~$y$ covers distinct elements $x_1$ and $x_2$ and a lower bound for $x_1$ and~$x_2$ exists, the interval $[x_1\meet x_2,y]$ is a polygon.
An \newword{upset} or \newword{order filter} is a subset $I\in L$ such that if $x\in I$ and $x\le y$, then $y\in I$.

\setpropnumber{partial u-p partial join}
\begin{lemma}\label{join partial u-p partial join}
Suppose $L$ is a cofinitary partial lower-polygonal join-semilattice and $X$ is an upset in $L$.
Suppose that, whenever $x_1,x_2,y\in X$ have $x_1\covered y$ and $x_2\covered y$ and $x_1\meet x_2$ exists, then $x_1\meet x_2\in X$.
Then $X$ is a partial meet-sublattice~of~$L$.
\end{lemma}

\section{Meet-congruences on the weak order}\label{weak sec}
In this section, we consider meet-congruences on the weak order on a Coxeter group, with no requirement that the Coxeter group is finite.
Last in the section, we specialize to the weak order on permutations.

\subsection{The weak order on a Coxeter group}
We assume the basic definitions and background on Coxeter groups and the weak order.
(See \cite{BjBr}, or for treatments more closely related to the goals of this paper, \cite{congruence,cambrian,typefree,regions10}.)
Let $(W,S)$ be a Coxeter system.
We will work with the right weak order, meaning that $ws\covers w$ whenever $w\in W$, $s\in S$, and $\ell(ws)>\ell(w)$.
The weak order is a finitary meet-semilattice \cite[Theorem~3.2.1]{BjBr} and is a lattice if and only if~$W$ is finite.
When $W$ is finite, the weak order is a semidistributive lattice (meaning that it is both meet-semidistributive and join-semidistributive), and when $W$ is infinite, every interval in the weak order is semidistributive.
This is a consequence of \cite[Theorem~8.1]{typefree}, \cite[Proposition~2.19]{typefree}, and \cite[Theorem~2.24]{FreeLattices}, as explained in the paragraph after \cite[Theorem~8.1]{typefree}.
Finally, the weak order is lower-polygonal.
This is easy to see, using the characterization of the weak order by inversion sets and well-known facts about inversion sets.
When $W$ is finite, the weak order is well known to be self-dual, and thus it is a polygonal lattice.

One general fact about meet-congruences is worth stating separately for the weak order, namely Proposition~\ref{quot partial}.

\begin{proposition}\label{weak quot partial}
A subset of $W$ is the set of bottom elements of a meet-congruence $\Theta$ of the weak order on $W$ if and only if the subset is a partial join-sublattice of $W$ and contains~$\0$.
In that case, $\pidown^\Theta$ sends an element $w\in W$ to the largest element of the subset that is below $x$.
\end{proposition}

An important example of a meet-congruence on the weak order is what might be called the Cambrian meet-congruence.
Given a Coxeter element $c$ (an element obtained as a product of the elements of $S$ in some order with no repeats), one defines a subset of $W$ called the $c$-sortable elements.
(See \cite{sortable,typefree}.)
These constitute a partial join-sublattice of $W$, as proved in \cite[Theorem~7.1]{typefree}.
(In fact, \mbox{\cite[Theorem~7.1]{typefree}} shows that the $c$-sortable elements are a meet-sublattice as well.)
Thus, Proposition~\ref{weak quot partial} says that there is a meet-congruence $\Theta_c$, the \newword{$c$-Cambrian meet-congruence}, such that $\pidown^{\Theta_c}(W)$ is the set of $c$-sortable elements.
The map~$\pidown^{\Theta_c}$, abbreviated as $\pidown^c$, is constructed recursively in~\cite{typefree}, and the fact that $\Theta_c$ is a meet-congruence is essentially \cite[Theorem~7.3]{typefree}.
Comparing with \cite[Theorem~1.1]{sort_camb}, we see that when $W$ is finite, the $c$-Cambrian meet-congruence coincides with the $c$-Cambrian lattice congruence.

The restriction of $\Theta_c$ to any lower interval in $W$ is a lattice congruence, and thus (as discussed in connection with Corollary~\ref{lattice nice meet}) the set of join-irreducible elements of the quotient of each interval coincides with the set of join-irreducible $c$-sortable elements in that interval.
Therefore, also globally, the set of join-irreducible elements of the quotient $\pidown^c(W)$ is exactly the set of join-irreducible $c$-sortable elements of $W$.
Theorems~\ref{mi mc thm}, \ref{ji sets coincide}, and \ref{contra} then imply the following theorem.

\begin{theorem}\label{camb meet gen}
Let $W$ be a Coxeter group and fix a Coxeter element $c$.

\begin{enumerate}[label=\bf\alph*., ref=\alph*]
\item\label{camb meet of mi}
The set $\sett{\MIconm(j):j\text{ is a join-irreducible $c$-sortable element}}$ is the unique minimal set of completely meet-irreducible meet-congruences whose meet is the $c$-Cambrian meet-congruence $\Theta_c$.  
\item\label{camb largest}
The meet-congruence $\Theta_c$ is the largest meet-congruence not contracting any edges $j_*\covered j$ such that $j$ is a join-irreducible $c$-sortable element of $W$.
\item\label{camb contra}
The set $\nonedges(\Theta)$ is the smallest set of edges $W$ that is closed under meet-contraforcing in polygons and contains all edges $j_*\covered j$ such that $j$ is a join-irreducible $c$-sortable element of~$W$.
\end{enumerate}
\end{theorem}

This characterization of the $c$-Cambrian meet-congruences invites us to generalize biCambrian lattice congruences beyond finite Coxeter groups as well.
Taking the obvious generalization of the definition in \cite{bicat}, the \newword{$c$-biCambrian meet-congruence} is the meet, in $\meetCon(W)$, of the $c$-Cambrian and $c^{-1}$-Cambrian meet-congruences.
In the case where $W$ is finite, the $c$\nobreakdash-biCambrian meet-congruence and the $c$\nobreakdash-biCambrian lattice congruence coincide, because the meet in $\meetCon(W)$ coincides with the meet in the lattice of lattice congruences.
When $W$ is finite, the quotients of $W$ modulo biCambrian lattice congruences have interesting combinatorics when~$c$ is bipartite (for all finite $W$; see~\cite{bicat}) and when~$c$ is linear (at least in types A and B; see \cite{Dilks,rectangle}).

Theorem~\ref{camb meet gen} combines with Corollary~\ref{special meet and join of uncontracted}.\ref{special meet of uncontracted} to give the following theorem.

\begin{theorem}\label{bicamb meet gen}  
Let $W$ be a Coxeter group and fix a Coxeter element $c$.
\begin{enumerate}[label=\bf\alph*., ref=\alph*]
\item\label{bicamb meet of mi}
$\sett{\MIconm(j):j\text{ is a $c$-sortable or $c^{-1}$-sortable join-irreducible element}}$\\
is the unique minimal set of completely meet-irreducible meet-congruences whose meet is the $c$-biCambrian meet-congruence $\Theta_c\meet\Theta_{c^{-1}}$.  
\item\label{bicamb largest}
$\Theta_c\meet\Theta_{c^{-1}}$ is the largest meet-congruence not contracting any edges $j_*\covered j$ such that $j$ is a join-irreducible and either $c$-sortable or $c^{-1}$-sortable.
\item\label{bicamb contra}
The set $\nonedges(\Theta)$ is the smallest set of edges $W$ that is closed under meet-contraforcing in polygons and contains all edges $j_*\covered j$ such that $j$ is a join-irreducible either $c$-sortable or $c^{-1}$-sortable.
\end{enumerate}
\end{theorem}

The join of two opposite Cambrian meet-congruences is also interesting.
Given any $w\in W$, a \newword{left descent} of $w$ is $s\in S$ such that $\ell(sw)<\ell(w)$.
Let $\des_L(w)\subseteq S$ be the set of left descents of~$w$. 
Write $\Theta_\des$ for the equivalence relation on $W$ given by $v\equiv_\Theta w$ if and only if $\des_L(v)=\des_L(w)$.

Given $J \subseteq S$, if the parabolic subgroup $W_J$ generated by $J$ is finite, write $w_0(J)$ for the longest element of $W_J$.
For any $w$, the parabolic subgroup $W_{\des_L(w)}$ is finite.
Define $\pidown^\des$ to be the map that sends $w\in W$ to $w_0(\des_L(w))$.
A lattice-congruence analog of the following theorem is presumably known when $W$ is finite.

\begin{theorem}\label{des m=1} 
Let $W$ be a Coxeter group.
\begin{enumerate}[label=\bf\alph*., ref=\alph*]
\item \label{des hom m=1}
$\des_L$ is a surjective meet-homomorphism from the weak order on $W$ to the containment order on subsets $J$ of $S$ such that $W_J$ is finite.
\item \label{des cong m=1}
$\Theta_\des$ is the corresponding meet-congruence of $W$.
\item \label{pides def m=1}
$\pidown^\des$ is the projection to bottom elements of $\Theta_\des$-classes.
\item \label{pidown des m=1}
$\Theta_\des$ is the join $\Theta_c\join\Theta_{c^{-1}}$ in the lattice of meet-congruences of $W$.
\item \label{pides char m=1}
$\pidown^\des(W)$ is the set of elements $w_0(J)$ such that $W_{J}$ is finite.
\item\label{des meet of mi m=1}
$\sett{\MIconm(s):s\in S}$ is the unique minimal set of completely meet-irreducible meet-congruences of $W$ whose meet is~$\Theta_\des$.  
\item \label{des largest m=1}
$\Theta_\des$ is the largest meet-congruence not contracting any edges $e\covered s$ such that $s\in S$.
\item \label{des contra m=1}
$\nonedges(\Theta_\des)$ is the smallest set of edges that contains all edges $e\covered s$ for all $s\in S$ and is closed under meet-contraforcing in polygons.
\end{enumerate}
\end{theorem}

\begin{proof}
Suppose $\Theta=\Theta_c\join\Theta_{c^{-1}}$.
Corollary~\ref{meet and join of uncontracted}.\ref{join of uncontracted} says that $\pidown^\des(W)$ is the set of elements that are both $c$-sortable and $c^{-1}$-sortable.
It follows from \mbox{\cite[Theorem~4.3]{typefree}} (a generalization of \cite[Theorem~4.1]{sortable}) that $v$ is both $c$-sortable and $c^{-1}$-sortable if and only $v=w_0(J)$ for some $J\subseteq S$ such that $W_J$ is finite.
In other words, ${\pdt(W)=\set{w_0(J):W_J\text{ is finite}}}$.
Furthermore, Proposition~\ref{quot partial} says that $\pdt$ maps each $w\in W$ to the largest such $w_0(J)$ that is below~$w$.
It is then immediate that $\pdt(w)=w_0(\des_L(w))$.
We see that $\pdt=\pidown^\des$, and Assertions~\ref{des hom m=1}--\ref{pides char m=1} follow.
It is immediate that $S$ is the set of join-irreducible elements of $\pidown^\des(W)$, so the remaining assertions follow by Theorems~\ref{mi mc thm} and~\ref{contra}.
\end{proof}

\subsection{Meet-congruences of the weak order on permutations}\label{perm sec}
In this section, we consider the weak order on a finite Coxeter group of type $A_{n-1}$, realized as the weak order on $S_n$, the set of permutations of $\set{1,\ldots,n}$.
We assume the most basic definitions and facts related to the weak order on permutations.

We will characterize the meet-forcing partial order on edges using Lemma~\ref{conab lemma}.
We describe an edge of the weak order on permutations as $\desedge\pi ba$, where $\pi\in S_n$ and~$ba$ is a descent of $\pi$ (meaning that $b$ is immediately before $a$ in the one-line notation for $\pi$ and $b>a$).
The notation $\desedge\pi ba$ denotes the edge $(a\,\,b)\pi\covered\pi$, where~$(a\,\,b)$ is the two-cycle containing $a$ and $b$ and thus $(a\,\,b)\pi$ is the permutation obtained by swapping $a$ and $b$ in the one-line notation for $\pi$.

It will be useful to review the definition of noncrossing arc diagrams from~\cite{arcs}.
We consider diagrams that consist of $n$ points in a vertical line identified with the numbers $1, \dots, n$ from bottom to top, and some (or no) curves connecting the points.
An \newword{arc} is a curve that connects a point $a$ to a strictly higher point~$b$, moving monotone upward from $a$ to $b$ and passing either to the left or to the right of each numbered point between $a$ and $b$.
A \newword{noncrossing arc diagram} is a such a diagram with no two arcs intersecting, except possibly at their endpoints, and no two arcs sharing the same upper endpoint or the same lower endpoint.
There is a bijection from $S_n$ to the set of noncrossing arc diagrams on $n$ points \mbox{\cite[Theorem 3.1]{arcs}}.
The noncrossing arc diagram corresponding to a permutation has a distinct arc for each of its descents, with the entries appearing on the left of the descent being left of the arc and similarly for entries appearing on the right.

\begin{figure}
\scalebox{1.00}{\includegraphics{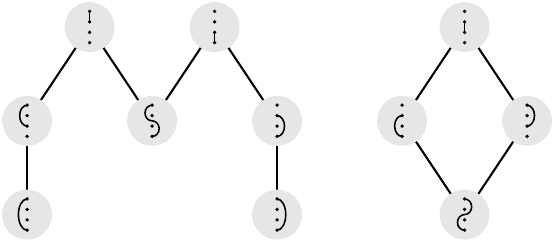}}
\caption{The counterclockwise subarc relation}
\label{sided fig}
\end{figure}

Given an arc $\alpha$ with endpoints $c < d$, write $L(\alpha)$ for the set of numbered points that are between $c$ and $d$ in value and left of $\alpha$.
Similarly let $R(\alpha)$ be the set of numbered points that are between $c$ and $d$ in value and right of $\alpha$. 
Then a \newword{subarc} of $\alpha$ is an arc $\alpha'$ with endpoints $a < b$ such that $c \leq a < b \leq d$ and $L(\alpha') = \{a + 1, \dots, b - 1\} \cap L(\alpha)$.
A subarc $\alpha'$ is a \newword{counterclockwise subarc} of $\alpha$ if either $a=c$ or $a$ is right of $\alpha$ and either $b=d$ or $b$ is left of~$\alpha$.
The terminology refers to the fact that one might rotate $\alpha$ counterclockwise to make it contain $c$ and~$d$.
As a special case, any arc is a counterclockwise subarc of itself.
Figure~\ref{sided fig} shows the counterclockwise subarc relation as a partial order on the arcs for $n=4$, with subarcs higher in the order.

\begin{theorem}\label{perm forcing}
Let $\desedge\pi ba$ and $\desedge\tau dc$ be edges in the weak order on permutations.
The following are equivalent.
\begin{enumerate}[label=\rm(\roman*), ref=(\roman*)]
\item\label{perms force}
$\desedge\pi ba$ meet-forces $\desedge\tau dc$.
\item \label{sided}
$\tau\le\pi$ and the arc associated to the descent $ba$ in $\pi$ is a counterclockwise subarc of the arc associated to $dc$ in $\tau$.
\item  \label{all that force}
$a$ and $b$ are entries of $\tau$ with $c\le a<b\le d$, with $b$ before $c$ in $\tau$, and with~$a$ after $d$ in $\tau$, such that there does not exist $e$ between $b$ and $a$ in $\tau$ with $a<e<b$, and $\pi$ is a permutation above $\tau$ in the weak order that has a descent $ba$.
\item \label{all forced}
$c$ and $d$ are entries of $\pi$ with $c\le a<b\le d$, with $d$ before $a$ in $\pi$, and with~$c$ after $b$ in $\pi$, and $\tau$ is a permutation that is below $\pi$ in the weak order and that has a descent $dc$ with $b$ before $c$ in $\tau$ and $a$ after $d$ in $\tau$.
\end{enumerate}
\end{theorem}
Conditions~\ref{all that force} and~\ref{all forced} in Theorem~\ref{perm forcing} are very similar, but each has a different use in mind.
Condition~\ref{all that force} is useful for finding all edges $(\pi,ba)$ that force a given edge $(\tau,dc)$ by finding all possible $ba$ first and then finding the possible $\pi$ for each $ba$.
Condition~\ref{all forced} is the opposite, finding all edges $(\tau,dc)$ forced by a given $(\pi,ba)$, beginning by finding all possible $dc$.

\begin{proof}
We list two more conditions that we will show to be equivalent to \ref{perms force}--\ref{all forced}.
\begin{enumerate}[label=\rm(\roman*), ref=(\roman*),start=5]
\item \label{noninv noninv}
$\tau\le\pi$ and every permutation $\le\tau$ that has $(b,a)$ as a non-inversion also has $(d,c)$ as a non-inversion.
\item\label{new lemma}
$\tau\le\pi$ and ${\tau\meet(a\,\,b)\pi\le(c\,\,d)\tau}$.
\end{enumerate}
Lemma~\ref{conab lemma} says that \ref{perms force}$\iff$\ref{new lemma}.
The inversion sets of $\pi$ and $(a\,\,b)\pi$ differ only in that $(b,a)$ is an inversion of~$\pi$ and not an inversion of $(a\,\,b)\pi$, and the analogous statement holds for~$\tau$ and $(c\,\,d)\tau$.
Thus, assuming that $\tau\le\pi$, the meet $\tau\meet(a\,\,b)\pi$ is the unique largest permutation that is below $\tau$ but does not have $(b,a)$ as an inversion.
Therefore, given $\tau\le\pi$, the condition ${\tau\meet(a\,\,b)\pi\le(c\,\,d)\tau}$ is precisely the statement that every permutation $\le\tau$ that has $(b,a)$ as a non-inversion also has $(d,c)$ as a non-inversion.
In other words, \ref{new lemma}$\iff$\ref{noninv noninv}.
We will show that \ref{sided}$\implies$\ref{all that force}$\implies$\ref{all forced}$\implies$\ref{noninv noninv}$\implies$\ref{sided}.
Since these conditions all explicitly include the requirement that $\tau\le\pi$, we assume $\tau\le\pi$ for the remainder of the proof.
Also, throughout the argument, we know that $ba$ is a descent of $\pi$ and $dc$ is a descent of~$\tau$ by the hypothesis that $\desedge\pi ba$ and $\desedge\tau dc$ are edges.

Suppose~\ref{sided}.
Then in particular $c\le a<b\le d$, $b$ is before $c$ in $\tau$, and~$a$ is after $d$ in $\tau$.
If there exists $e$ between $b$ and $a$ in $\tau$ with $a<e<b$, then no permutation $\pi\ge\tau$ has a descent $ba$.
Since $\pi$ has a descent $ba$ by hypothesis, we have established~\ref{all that force}.
Now supposing~\ref{all that force}, since $\pi\ge\tau$ and $(b,c)$ is an inversion of~$\tau$, also $c$ is after $b$ in $\pi$.
Similarly, since $(d,a)$ is an inversion of $\tau$, also $d$ is before $a$ in~$\pi$, so~\ref{all forced} holds.
Now suppose \ref{all forced}.
Then $\tau$ contains a (not-necessarily adjacent) subsequence $bdca$ or (if $a=c$) $bda$ or (if $b=d$) $bca$ or (if $a=c$ and $b=d$) $ba$.
Since $c\le a<b\le d$, we see in each case that every permutation $\le\tau$ that has $(b,a)$ as a non-inversion also has $(d,c)$ as a non-inversion, and this is~\ref{noninv noninv}.  

Suppose~\ref{noninv noninv}. 
If $b>d$ or if $b$ is right of the descent $dc$ in $\tau$, we can construct a permutation $\sigma<\tau$ from $\tau$ by removing the subsequence consisting of $b$ and every entry $>b$ that occurs after $b$ and then replacing those entries, in the same relative order, at the end.
We see that $\sigma$ has $(b,a)$ as a non-inversion but $(d,c)$ as an inversion, and we conclude by this contradiction that $b\le d$ and $b$ is left of $dc$ in $\tau$.
We can show similarly that $c\le a$ and $a$ is right of $dc$.
It remains to show that every entry $e$ of $\pi$ with $a<e<b$ is on the same side of $ba$ in $\pi$ as it is of $dc$ in $\tau$.
But if $e$ is left of $ba$ in $\pi$, then $(b,e)$ is a non-inversion of $\pi$, so $(b,e)$ is a non-inversion of $\tau$ because $\tau\le\pi$.
Thus, in $\tau$, $e$ is left of $b$, which is left of $dc$.
Similarly, if $e$ is right of $ba$ in $\pi$, then $(a,e)$ is a non-inversion of $\pi$ and thus a non-inversion of $\tau$, so in $\tau$, $e$ is right of $a$, which is right of $dc$.
We have established~\ref{sided}, and this completes the proof that \ref{sided}$\implies$\ref{all that force}$\implies$\ref{all forced}$\implies$\ref{noninv noninv}$\implies$\ref{sided}.
\end{proof}

We now translate Theorem~\ref{perm forcing} into a result on join-forcing in the sense of Proposition~\ref{join vague characterization}.
So far, we have viewed each arc in the noncrossing arc diagram corresponding to a permutation as a descent in the permutation.
For instance: If $\sigma \in S_n$ and $\alpha$ is some arc in the noncrossing arc diagram of $\sigma$ with endpoints~$a$ and~$b$ such that $a < b$, then $\alpha$ is associated to the descent $ba$ in $\sigma$.
However, defining~$\pi$ to be $(a \ b)\sigma$, the same arc $\alpha$ can be viewed as an ascent $ab$ of $\pi$.
(Saying that $ab$ is an ascent of $\pi$ means that $a<b$ and $a$ is immediately before $b$ in the one-line notation for $\pi$.)
The entries appearing on the left of the ascent $ab$ in $\pi$ are precisely the points on the left of $\alpha$, and similarly for the entries appearing on the right.
We describe this edge as $\ascedge\pi ab$, which is the same edge as $\desedge\sigma ba$.

Given an arc $\alpha$ with endpoints $c < d$, an arc $\alpha'$ with endpoints $a < b$ is an \newword{clockwise subarc} of $\alpha$ if $c \leq a < b \leq d$, either $a=c$ or $a$ is left of $\alpha$ and either $b=d$ or $b$ is right of~$\alpha$.
As a special case, any arc is an clockwise subarc of itself.
A picture of the clockwise subarc relation can be obtained from Figure~\ref{sided fig} by reflecting each arc in a vertical line containing its endpoints.

\begin{theorem}\label{perm join-forcing}
Let $\ascedge\pi ab$ and $\ascedge\tau cd$ be edges in the weak order on permutations.
The following are equivalent.
\begin{enumerate}[label=\rm(\roman*), ref=(\roman*)]
\item\label{perms force join}
$\ascedge\pi ab$ join-forces $\ascedge\tau cd$.
\item \label{sided join}
$\tau\ge\pi$ and the arc associated to the ascent $ab$ in $\pi$ is an clockwise subarc of the arc associated to $cd$ in $\tau$.
\item  \label{all that force join}
$a$ and $b$ are entries of $\tau$ with $c\le a<b\le d$, with $b$ after $c$ in $\tau$, and with~$a$ before $d$ in $\tau$, such that there does not exist $e$ between $a$ and $b$ in $\tau$ with $a<e<b$, and $\pi$ is a permutation below $\tau$ in the weak order that has a ascent $ab$.
\item \label{all forced join}
$c$ and $d$ are entries of $\pi$ with $c\le a<b\le d$, with $d$ after $a$ in $\pi$, and with~$c$ before $b$ in $\pi$, and $\tau$ is a permutation that is above $\pi$ in the weak order and that has an ascent $cd$ with $b$ after $c$ in $\tau$ and $a$ before $d$ in $\tau$.
\end{enumerate}
\end{theorem}

\subsection{Arc-based meet-congruences}\label{ab mc sec}   
Theorem~\ref{perm forcing} suggests the definition of a special class of meet-congruences of the weak order on $S_n$.
A meet-congruence~$\Theta$ on~$S_n$ is \newword{arc-based} if, for every arc $\alpha$, whenever $\Theta$ contracts \emph{some} edge whose associated arc is $\alpha$, then $\Theta$ contracts \emph{every} edge whose associated arc is $\alpha$.
If an arc-based meet-congruence $\Theta$ contracts some edge (and therefore all edges) with associated arc~$\alpha$, we say that $\Theta$ \newword{contracts} $\alpha$.
An arc-based meet-congruence~$\Theta$ is determined by the set of arcs it contracts and the quotient $\pdt(S_n)$ consists of the permutations whose noncrossing arc diagrams use only uncontracted arcs.
Thus the following proposition characterizes arc-based meet-congruences.

\begin{proposition}\label{arc based}
A set $U$ of arcs is the set of \emph{un}contracted arcs of some arc-based meet-congruence $\Theta$ on $S_n$ if and only if $U$ is closed under passing to counterclockwise subarcs.
\end{proposition}
\begin{proof}
Let $\E$ be the set of edges associated to arcs \emph{not} in~$U$.
We will show that there exists a meet-congruence $\Theta$ with $\edges(\Theta)=\E$ if and only if $U$ is  closed under passing to counterclockwise subarcs.

Suppose $U$ is closed under passing to counterclockwise subarcs.
Then Theorem~\ref{perm forcing} implies that $\E$ is closed under meet-forcing and thus in particular closed under meet-forcing in polygons.
In any polygon in $S_n$, each bottom edge is associated to the same arc as the opposite top edge, and we easily conclude that $\E$ is transitively closed in polygons.
Theorem~\ref{mc and lp forcing} now implies that there exists a meet-congruence~$\Theta$ with $\edges(\Theta)=\E$, or in other words an arc-based meet-congruence~$\Theta$ such that $U$ is the set of uncontracted arcs of $\Theta$.

Conversely, suppose there exists a meet-congruence $\Theta$ with $\edges(\Theta)=\E$.
In particular, $\Theta$ is arc-based.
Suppose $\alpha\in U$ has endpoints $c<d$ and suppose $\alpha'$ is a counterclockwise subarc of $\alpha$ with endpoints $a<b$.
Let $\tau$ be the permutation 
\[1\cdots(c-1)L(\alpha)\,dc\,R(\alpha)(d+1)\cdots n,\] 
where we have reused the symbol $L(\alpha)$ to denote the \emph{sequence} consisting of the elements of the \emph{set} $L(\alpha)$ in increasing order, and similarly $R(\alpha)$.
Since $\alpha'$ is a counterclockwise subarc of $\alpha$, either $b=d$ or $b\in L(\alpha)$.
Note that every entry between $b$ and~$d$ is greater than $b$, so we can go up in the weak order by removing~$b$ and replacing it after $d$.
(Or, if $b=d$, we do nothing.)
Similarly, either $a=c$ or $a\in R(\alpha)$.
Every entry between $c$ and $a$ is less than $a$, so we can go further up in the weak order by removing $a$ and replacing it before $c$.
(Or, if $a=c$, we do nothing.)
Let~$\pi$ be the resulting permutation.
By construction, the arc associated to the descent $ba$ in $\pi$ is $\alpha'$.
Since $\alpha\in U$, $(\tau,dc)\not\in\edges(\Theta)$.
Since by supposition $\alpha'$ is a counterclockwise subarc of $\alpha$, Theorem~\ref{perm forcing} implies that also $(\pi,ba)\not\in\edges(\Theta)$.
We conclude that $\alpha'\in U$.
\end{proof}

\begin{figure}
\scalebox{1.00}{
\includegraphics{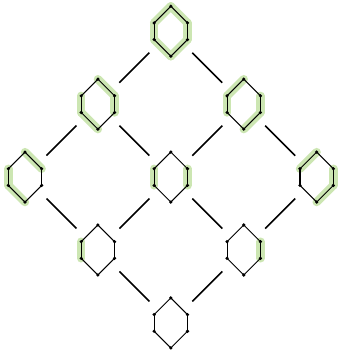}
}
\caption{$\abmeetCon(S_3)$}
\label{ab con meet S3}
\end{figure}

We now describe the lattice of arc-based meet-congruences in terms of the join-irreducible arc-based meet-congruences. 
Write $\abmeetCon(S_n)$ to denote the set of all arc-based meet-congruences on $S_n$, partially ordered as a subposet of $\meetCon(S_n)$.
The case $n=3$ is illustrated in Figure~\ref{ab con meet S3}.
We will prove the following theorem.

\switchmargin

\begin{theorem} \label{ac mc lattice}
$\abmeetCon(S_n)$ is a sublattice of $\meetCon(S_n)$ and thus a sublattice of the partition lattice of $S_n$.
Furthermore, $\abmeetCon(S_n)$ is a distributive lattice.
\end{theorem}

The following proposition accomplishes most of the proof of Theorem~\ref{ac mc lattice}.
In the proposition, the notation $\Theta_1 \join \Theta_2$ means the join in $\meetCon(S_n)$.
When we have proved Theorem~\ref{ac mc lattice}, we will know that that is the same as the join in $\abmeetCon(S_n)$.

\begin{proposition} \label{ac mc join}
Suppose $\Theta_1, \Theta_2 \in \abmeetCon(S_n)$. 
Then for all edges $\tau \lessdot \pi$, $\tau \equiv_{\Theta_1 \join \Theta_2} \pi$ if and only if $\tau \equiv_{\Theta_1} \pi$ or $\tau \equiv_{\Theta_2} \pi$.
\end{proposition}

\begin{proof}
The join in $\meetCon(S_n)$ is the transitive closure of union of equivalence relations by Proposition~\ref{meetCon sub}.
Thus if $\tau \equiv_{\Theta_1} \pi$ or $\tau \equiv_{\Theta_2} \pi$, then also $\tau \equiv_{\Theta_1 \join \Theta_2} \pi$.
The remainder of the proof amounts to showing that for $\Theta_1, \Theta_2 \in \abmeetCon(S_n)$, the union of equivalence classes is already transitively closed.

Suppose for the sake of contradiction that there exists $\tau \covered \pi$ with $\tau \equiv_{\Theta_1 \join \Theta_2} \pi$ but $\tau \not\equiv_{\Theta_1} \pi$ and $\tau \not\equiv_{\Theta_2} \pi$.
Choose such $\tau \covered \pi$ to minimize $\pi$ among such edges.
That is, if $\tau' \covered \pi'$ has $\tau' \equiv_{\Theta_1 \join \Theta_2} \pi'$ and $\pi' < \pi$, then $\tau' \equiv_{\Theta_1} \pi'$ or $\tau' \equiv_{\Theta_2} \pi'$.
Since $\tau \equiv_{\Theta_1 \join \Theta_2} \pi$, there exists a sequence $\tau = \tau_0, \dots, \tau_k = \pi$ and such that $\tau_{i-1} \equiv_{\Theta_1} \tau_i$ or $\tau_{i-1} \equiv_{\Theta_2} \tau_i$ for all $i \in \{1, \cdots, k\}$.
By the order-convexity of the equivalence classes, we can find such a sequence with $\tau_{i-1} \covered \tau_i$ or $\tau_{i-1} \covers \tau_i$ for all $i \in \{1, \cdots, k\}$.
Further, since the weak order on $S_n$ is a polygonal lattice and $\Theta_1$ and $\Theta_2$ are closed under meet-forcing in polygons, using an argument similar to the one in the proof of Lemma~\ref{mclp force lemma 1}, we obtain a sequence $\tau=\tau_0 \covers \cdots \covers \tau_{i-1} \covers \tau_i \covered \tau_{i-1} \covered \cdots \covered \tau_k=\pi$ for some $i \in \{1, \cdots, k\}$.

Since $\tau \not\equiv_{\Theta_1} \pi$ and $\tau \not\equiv_{\Theta_2} \pi$, we see that $k > 1$ and $\tau_{k-1} \neq \tau$.
Let ${\sigma = \tau \meet \tau_{k-1}}$.
Since the interval $[\sigma, \pi]$ is a polygon and because $\tau \equiv_{\Theta_1 \join \Theta_2} \pi \equiv_{\Theta_1 \join \Theta_2} \tau_{k-1}$, meet-forcing in polygons implies that every edge in the polygon $[\sigma, \pi]$ is contracted by~${\Theta_1 \join \Theta_2}$.
Now the minimality of $\tau \covered \pi$ implies that every edge in the polygon is contracted either by $\Theta_1$ or by $\Theta_2$.
Thus, if $\sigma \covered \sigma'$ is the opposite bottom edge for $\tau \covered \pi$ in the polygon $[\sigma, \pi]$, then either $\sigma \equiv_{\Theta_1} \sigma'$ or $\sigma \equiv_{\Theta_2} \sigma'$.
Since opposite top and bottom edges in a polygon correspond to the same arc and since $\Theta_1$ and~$\Theta_2$ are arc-based, we conclude that either $\tau \equiv_{\Theta_1} \pi$ or $\tau \equiv_{\Theta_2} \pi$.
This contradiction completes the proof.
\end{proof}

\begin{proof}[Proof of Theorem~\ref{ac mc lattice}]  
Suppose $\Theta_1, \Theta_2 \in \abmeetCon(S_n)$. 
We want to show that ${\Theta_1\meet\Theta_2}$ and $\Theta_1\join\Theta_2$ (the meet and join in $\meetCon(S_n)$) are both arc-based.
Because $\meetCon(S_n)$ is a sublattice of the partition lattice, for $\tau,\pi\in S_n$ we have $\tau\equiv_{\Theta_1\meet\Theta_2}\pi$ if and only if $\tau\equiv_{\Theta_1}\pi$ and $\tau\equiv_{\Theta_2}\pi$.
The fact that $\Theta_1\meet\Theta_2$ is arc-based follows immediately.
The fact that $\Theta_1\join\Theta_2$ is arc-based is an immediate consequence of Proposition~\ref{ac mc join}.

Recall that by Theorem~\ref{ji mc thm}.\ref{join_smallest_meet_cong}, a meet-congruence $\Theta$ is determined by $\edges(\Theta)$.
The fact about $\Theta_1\meet\Theta_2$ from the paragraph above, specialized to the case where $\tau\covered\pi$, can be restated to say that $\edges(\Theta_1\meet\Theta_2)=\edges(\Theta_1)\cap\edges(\Theta_2)$.

Proposition~\ref{ac mc join} can be restated as ${\edges(\Theta_1\join\Theta_2)=\edges(\Theta_1)\cup\edges(\Theta_2)}$.
Since union and intersection distribute over each other, we conclude that $\abmeetCon(S_n)$ is a distributive lattice.
\end{proof}

Given any arc $\alpha$, let $\abJIconm(\alpha)$ denote the unique smallest arc-based meet-congruence that contracts~$\alpha$.
This is the meet in $\abmeetCon(S_n)$ of all the arc-based meet-congruences that contract~$\alpha$.

\begin{theorem} \label{ac mc dist} 
The map $\alpha\mapsto\abJIconm(\alpha)$ is an isomorphism from the set of arcs on $n$ points, partially ordered by the counterclockwise subarc relation, to the subposet $\JIrr(\abmeetCon(S_n))$ of $\abmeetCon(S_n)$.
\end{theorem}
\begin{proof}
Suppose $\alpha$ is an arc.
By the definition of $\abJIconm(\alpha)$, every arc-based meet-congruence strictly smaller than $\abJIconm(\alpha)$ fails to contract $\alpha$.
Proposition~\ref{ac mc join} implies that if two meet-congruences fail to contract~$\alpha$, then their join also fails to contract~$\alpha$.
That is, if two meet-congruences are strictly smaller than $\abJIconm(\alpha)$, then their join in $\abmeetCon(S_n)$ is strictly smaller than $\abJIconm(\alpha)$.
In other words, $\abJIconm(\alpha)$ is join-irreducible.
Every arc-based meet-congruence $\Theta$ is the join of the meet-congruences $\abJIconm(\alpha)$ such that $\Theta$ contracts $\alpha$.
Thus every join-irreducible meet-congruence is of the form $\abJIconm(\alpha)$.
We see that $\alpha\mapsto\abJIconm(\alpha)$ is a bijection from the set of arcs on $n$ points to $\JIrr(\abmeetCon(S_n))$.
The assertion that this map is an isomorphism now follows from Proposition~\ref{arc based}.
\end{proof}

\begin{remark}
Although arc-based meet-congruences seem to be a natural class of meet-con\-gru\-ences, we are not aware of any examples of arc-based meet-congruences ``in nature'' aside from lattice congruences, which are always arc-based.
\end{remark}

\begin{remark}\label{shard based}
In \cite{fanmeet}, we define ``shard-based'' meet-congruences of the posets of regions, which generalize arc-based meet-congruences.
The topic of \cite{fanmeet} is ``fan-based'' meet-congruences, meaning meet-congruences that define a coarsening of the fan whose maximal faces are the regions.
Under suitable hypotheses, we show that a meet-congruence that is both shard-based and fan-based is in fact a lattice congruence.
\end{remark}

\end{document}